%% file: main.tex
\input{preamble}

\date{}

\title{Outer automorphism groups of III$_1$ factors}
\author{Sergiu Novac\thanks{KU Leuven, Department of Mathematics, Leuven (Belgium), sergiu.novac@kuleuven.be. Supported by PhD grant 11A1A26N funded by the Research Foundation Flanders (FWO).} \and Stefaan Vaes\thanks{KU~Leuven, Department of Mathematics, Leuven (Belgium), stefaan.vaes@kuleuven.be. Supported by FWO research project G016325N of the Research Foundation Flanders and by Methusalem grant METH/21/03 –- long term structural funding of the Flemish Government.}}

\begin{document}

\maketitle

\begin{abstract}\noindent
    We prove that every second countable locally compact group $G,$ and more generally, every centraliser group $G,$  which contains a copy of the real numbers in its centre can be realised as the outer automorphism group of a full III$_1$ factor $M$ with separable predual in such a way that the inclusion of $\R$ into $Z(G)$ is identified with the modular homomorphism $\delta_M:\R\to Z(\Out(M)).$ 
\end{abstract}
\section{Introduction and main results}

\input{Introduction}

\section{Preliminaries and conventions}
We will assume throughout all our von Neumann algebras have separable predual. We will nevertheless still spell out this assumption in the main results for the sake of clarity.

\input{Preliminaries}

\section{Realising $\R$-groups as centraliser groups}\label{Section:R-groups}
\input{CentraliserGroups}

\section{Computation of the outer automorphism group}\label{Section:OuterAutomorphismsComputation}
\input{OuterAutomorphismComputation}

\section{Group construction}\label{Section:GroupConstruction}
\input{GroupConstruction}

\section{Cocycle superrigidity}\label{Section:CocycleSuperrigidity}
\input{CocycleSuperrigidity}

\printbibliography

\end{document}

%% file: preamble.tex
\documentclass[11pt,a4paper]{article}
\usepackage[backend=biber,style=alphabetic,]{biblatex}

\usepackage{graphicx} % Required for inserting images
\usepackage{geometry}
\usepackage{amsfonts}
\usepackage{amsmath}
\usepackage{amssymb}
\usepackage{amsthm}
\usepackage{hyperref}
\usepackage{cleveref}
\usepackage{faktor}
\usepackage{enumerate}
\usepackage{physics}
\usepackage{quiver}
\usepackage{wrapfig}
\usepackage{mathtools}
\usepackage{enumitem}

\renewcommand{\a}{\alpha}
\renewcommand{\b}{\beta}
\newcommand{\y}{\gamma}

\newcommand{\e}{\varepsilon}
\renewcommand{\t}{\tau}
\renewcommand{\l}{\lambda}
\newcommand{\s}{\sigma}
\newcommand{\p}{\varphi}
\newcommand{\w}{\omega}

\newcommand{\D}{\mathcal{D}}

\newcommand{\G}{\Gamma}
\newcommand{\n}{\mathfrak{n}}

\renewcommand{\L}{\Lambda}

\newcommand{\R}{\mathbb{R}}
\newcommand{\C}{\mathbb{C}}

\newcommand{\N}{\mathbb{N}}
\newcommand{\F}{\mathbb{F}}

\newcommand{\Z}{\mathcal{Z}}
\renewcommand{\H}{\mathcal{H}}
\newcommand{\U}{\mathcal{U}}
\newcommand{\K}{\mathcal{K}}
\newcommand{\A}{\mathcal{A}}
\newcommand{\LL}{\mathcal{L}}
\newcommand{\B}{\mathcal{B}}

\newcommand{\M}{\mathcal{M}}

\newcommand{\NN}{\mathcal{N}}
\newcommand{\FF}{\mathcal{F}}
\newcommand{\GG}{\mathcal{G}}
\newcommand{\E}{\mathcal{E}}
\newcommand{\m}{\mathfrak{m}}

\newcommand{\Aut}{\text{Aut}}
\newcommand{\Out}{\text{Out}}
\newcommand{\Inn}{\text{Inn}}
\newcommand{\id}{\text{id}}
\newcommand{\Ad}{\text{Ad}}

\newcommand{\Norm}{\text{Norm}}

\newcommand{\Stab}{\text{Stab}}

\renewcommand{\aa}{\tilde{\a}}
\newcommand{\NNN}{\tilde{N}}

\newcommand{\<}{\langle}
\renewcommand{\>}{\rangle}

\newcommand{\tens}{\mathbin{\overline{\otimes}}}

\newtheorem{theorem}{Theorem}[section]
\newtheorem{proposition}[theorem]{Proposition}
\newtheorem{lemma}[theorem]{Lemma}

\newtheorem*{proposition*}{Proposition}
\newtheorem*{theorem*}{Theorem}

\theoremstyle{definition}
\newtheorem{definition}[theorem]{Definition}
\newtheorem{example}[theorem]{Example}
\newtheorem{remark}[theorem]{Remark}
\newtheorem*{definition*}{Definition}
\newtheorem*{assumptions*}{Group Assumptions}
\newtheorem{construction}[theorem]{Construction}

\newcommand{\wh}{\widehat}

\newcommand{\acts}{\curvearrowright}

\newcounter{assumptionlist}

\newenvironment{assumptionlist}
  {\refstepcounter{assumptionlist}%
   \par\medskip
   \phantomsection
   \label{assumptions}%
   \noindent\textbf{Assumptions}
   \begin{enumerate}[label=(A\arabic*), ref=A\arabic*]}
  {\end{enumerate}\medskip}

\makeatletter
\newcommand{\alternativeitem}[2]{%
  \item[(#1)]%
  \phantomsection
  \def\@currentlabel{#1}%
  \label{#2}%
}
\makeatother

\theoremstyle{plain}
\newtheorem*{namedthm}{\namedthmname}
\newcounter{namedthm}



\newcommand{\bisub}[3]{%
  {\vphantom{#2}}_{#1}#2_{#3}%
}

%% file: Introduction.tex
\newtheorem{introthm}{Theorem}
\renewcommand{\theintrothm}{\Alph{introthm}}

\newtheorem{introprop}[introthm]{Proposition}
\newtheorem{introlemma}[introthm]{Lemma}
\newtheorem{introcor}[introthm]{Corollary}

\theoremstyle{definition}
\newtheorem{introdef}[introthm]{Definition}
\newtheorem{introexample}[introthm]{Example}

\theoremstyle{remark}
\newtheorem{introremark}[introthm]{Remark}

The study of outer automorphism groups of von Neumann algebras can be traced back to as early as 1973, when Alain Connes asked whether it is possible for a II$_1$ factor to only admit inner automorphisms -- note this is always the case for type I factors, but through Connes' work on modular theory, the same will always fail in the type III setting. The same question also arises in the work of Sakai \cite{SakOuter} where he considered the flip map on a tensor product $M\tens M$ and showed this map is inner if and only if $M$ is a type I factor.

% While it's not hard to see that this is not the case for the hyperfinite II$_1$ factor $\mathcal{R}$, Blattner's striking 1985 result in \cite{Blattner} shows that in fact $\Out(\mathcal{R})$ contains an algebraic copy of every second countable locally compact group. At the other end of the spectrum, Connes proves in \cite{ConnesOuter} that every II$_1$ factor with property (T) has a countable outer automorphism group. Of course, treading on property (T) teritory, one cannot not mention Connes' rigidity conjecture (\cite{ConnesRigidityConjecture}) which in turn inspired one of Jones' millenium problems (\cite{JonesConjecture}), proposing that for an ICC group $G$ that enjoys Kazhdan's property (T) one has $\Out(L(G))\cong \text{Char}(G)\rtimes \Out(G).$  Remarkable progress on this topic has been done by Chifan, Ioana, Osin and Sun in \cite{ChifanIoanaOsinSun} where they verify Jones' conjecture for a large class of groups.

Adrian Ioana, Jesse Peterson and Sorin Popa answered Connes' question in the affirmative in \cite{IoanaPetersonPopa}. Their work in fact goes a step further, proving one can realise any separable compact abelian group as the outer automorphism group of a separable II$_1$ factor. Subsequently, \cite{FalguieresVaes} pushed this result further and concluded that every compact group arises as the outer automorphism group of a II$_1$ factor. One should note, however, that these are existence results relying on the Baire category theorem, whereas the first explicit example of a II$_1$ factor with trivial outer automorphism group only appears slightly later in the work of Popa and Vaes - see \cite{PopaVaesFirst}.

This leads to the so-called \textit{realisation problem}, which in the II$_1$ setting asks which Polish groups can arise as outer automorphism groups of full II$_1$ factors with separable predual. The current state-of-the-art on this topic was obtained in \cite{VaesLocCompactGroups}, where it is proved that every second countable locally compact group can be realised in this fashion. This result relies on \cite{PopaVaesW*Embeddings}, which in turn revisits results from \cite{Deprez10} and \cite{Deprez13}. The realisation is done in two stages. First, every second countable locally compact group is shown to belong to the class of centraliser groups introduced in \cite[Definition B]{VaesLocCompactGroups} and subsequently one appeals to \cite{Deprez10}, or indeed \cite{PopaVaesW*Embeddings}, which ensure every centraliser group is the outer automorphism group of a II$_1$ factor with separable predual.

In the non-tracial setting, however, the story is considerably more succinct: the only result on the matter appears in \cite{Soham} which constructs the first III$_1$ factor with the smallest possible outer automorphism group. Indeed, by the work of Connes and Tomita-Takesaki -- see Section \ref{ModularTheoryPreliminaries} for details on modular theory -- the modular homomorphism $\delta_M:\R\to Z(\Out(M))$ of a III$_1$ factor is a continuous injective homomorphism mapping into the centre of the outer automorphism group of $M.$ As such, $\delta_M$ provides a canonical obstruction to the realisation problem -- in particular, the factor constructed in \cite{Soham} has the property that the image of the modular homomorphism is already the entire outer automorphism group. Our main result below shows that in the case of second countable locally compact groups the modular homomorphism is, in fact, the only obstruction.

\begin{introthm}\label{MainTheorem}
Suppose $G$ is a second countable locally compact group together with a continuous injective homomorphism to its centre $\delta:\R\to Z(G).$ Then there is a full III$_1$ factor $M$ with separable predual such that $G\cong \Out(M)$ in a way which identifies $\delta$ with the modular homomorphism $\delta_M$ of $M.$
\end{introthm}

Since very often we will need to keep track of a Polish group $G$ \textit{together} with a distinguished homomorphism from the reals to its centre, we introduce the following definition:

\begin{introdef}
    We call an $\R$-group any pair $(G,\delta)$ consisting of a Polish group $G$ together with a continuous homomorphism $\delta:\R\to Z(G).$ A homomorphism between two $\R$-groups $(G_1,\delta_1)$ and  $(G_2,\delta_2)$ is a continuous group homomorphism $\theta:G_1\to G_2$ that intertwines the structure maps: $\theta\circ \delta_1=\delta_2.$ If $\theta$ is bijective, we call it an isomorphism of $\R$-groups.
\end{introdef}

In particular, if $M$ is a full factor, then the pair $\left(\Out(M),\delta_M \right)$ consisting of the outer automorphism group together with the modular homomorphism of $M$ defines an $\R$-group. Another example arises as follows: let $A$ be any von Neumann algebra with separable predual on which we fix a faithful normal state $\p$. For a subgroup $H$ of the group $\Aut(A,\p)$ of state-preserving automorphisms, we denote by $\Aut(A,\p)^H$ the centraliser of $H$ inside $\Aut(A,\p).$ Then $\left( \Aut(A,\p)^H,\s^\p \right)$ is an $\R$-group. If $\p$ happens to be a trace on $A,$ we call $\Aut(A,\p)^H$ a centraliser group of finite type, whereas if $A$ is a III$_1$ factor, we call $(\Aut(A,\p)^H,\s^\p)$ a centraliser group of type III$_1$ -- see Definition \ref{CentralisersDefinition}.

Consequently, in Section \ref{Section:R-groups} we prove:

\begin{introthm}\label{TheoremCentralisers}
    Suppose $(G,\delta)$ is an $\R$-group for which $G$ is a centraliser group of finite type and $\delta$ is injective. Then $(G,\delta)$ is a centraliser group of type III$_1$. Moreover, if $G$ as a centraliser group of finite type can be realised on a hyperfinite von Neumann algebra, then $(G,\delta)$ can be realised as a centraliser group of type III$_1$ on the hyperfinite III$_1$ factor.
\end{introthm}

Sections \ref{Section:OuterAutomorphismsComputation}, \ref{Section:GroupConstruction}, and \ref{Section:CocycleSuperrigidity} are dedicated to the second part of our realisation argument, in the form below:

\begin{introthm}\label{TheoremOuterAutomorphism}
    Every centraliser group of type III$_1$ is isomorphic as an $\R$-group to $\left( \Out(M),\delta_M \right)$ for some full III$_1$ factor $M$ with separable predual.
\end{introthm}

Theorem \ref{MainTheorem} then follows as a corollary of Theorems \ref{TheoremCentralisers}, \ref{TheoremOuterAutomorphism}, together with \cite[Remark D]{VaesLocCompactGroups} which proves every second countable locally compact group is a centraliser group of finite type.

The approach in proving Theorem \ref{TheoremOuterAutomorphism} is as follows. One begins with an abstract state-preserving action $\L \overset{\beta}{\acts} (A_0,\p_0)$ together with an embedding $\L\hookrightarrow \G$ into a larger group $\G$ and applies the coinduction construction described in Section \ref{DefCoinduction}. This produces an action of $\G$ on $(A,\p) = (A_0,\p_0)^{\tens \G/\L}$ and the full III$_1$ factor $M = A \rtimes \G$, which has separable predual. There is a canonical $\R$-group homomorphism $\Phi:\left( \Aut(A_0,\p_0)^{\beta(\Lambda)},\sigma^{\p_0}\right)\longrightarrow \left( \Out(M),\delta_M \right).$ Section \ref{Section:OuterAutomorphismsComputation} provides a series of assumptions which ensure $\Phi$ is in fact an isomorphism of $\R$-groups. Section \ref{Section:GroupConstruction} provides an explicit example of such groups $\L\hookrightarrow \G$ and action $\b$, ensuring that we can indeed realise the assumptions in Section \ref{Section:OuterAutomorphismsComputation}.

The results of Section \ref{Section:OuterAutomorphismsComputation} rely on a cocycle superrigidity theorem for the natural action of $\G$ on the continuous core $c_\p(A)$. This action is $s$-malleable relative to the subalgebra $L_\p(\R) \subset c_\p(A)$, in the sense of \cite{PopaICM}. Cocycle superrigidity can therefore be proven by a variant of the arguments in \cite{PopaCocycle} and \cite{PopaSpectralGap}. In the past 15 years, several such variants of Popa's cocycle superrigidity appeared in the literature, always following the proof scheme of \cite{PopaCocycle} and \cite{PopaSpectralGap}. The reason is that the abstract properties of $s$-malleability and spectral gap rigidity introduced by Popa do not suffice in themselves to establish cocycle superrigidity, but have to be complemented in each variant by a structural property of the specific family of actions under consideration. In Section \ref{Section:CocycleSuperrigidity}, we propose a new abstract property that, combined with $s$-malleability and spectral gap rigidity, yields cocycle superrigidity. This covers all the variants of Popa's theorem in the literature and also caters for our specific situation. 

%% file: Preliminaries.tex
\subsection{ Automorphism groups}\label{OuterAutomorphismsPreliminaries}
For a von Neumann algebra $M,$ we denote by $\Aut(M)$ the group of all its *-automorphisms, recalling these are automatically normal. We denote by $\Inn(M)=\{ \Ad(u): u\in \U(M)\}$ the normal subgroup consisting of inner automorphisms and by $\Out(M)=\faktor{\Aut(M)}{\Inn(M)}$ the outer automorphism group.  

As in \cite[Ch. X, Section 1]{TakesakiII} we endow $\Aut(M)$ with the topology of pointwise norm convergence on the predual, called the \textit{u-topology}. If the predual $M_*$ is separable, this topology makes $\Aut(M)$ into a Polish group. In general, however, $\Inn(M)$ is not closed in this topology. If it does happen that $\Inn(M)$ is closed in the u-topology,  $M$ is said to be \textit{full} and the quotient topology on $\Out(M)$ makes it into a Polish group.

Throughout the paper we use the following notation: whenever $H\leq G$ is a subgroup we denote by $G^H$ the centraliser of $H$ in $G.$ The choice of notation is motivated by the observation that this centraliser coincides with the fixed-point subgroup of $G$ under the conjugation action of $H.$ Similarly, if $G\overset{\a}\acts (A,\p)$ is a state-preserving action of a group on a von Neumann algebra, we write either $\Aut(A,\p)^G$ or $\Aut(A,\p)^\a$ for the subgroup of all state-preserving automorphisms which commute with the given action.

\subsection{Modular theory}\label{ModularTheoryPreliminaries}
For a thorough treatment of modular theory we refer the reader to \cite{TakesakiII}. We include for convenience a few facts used throughout the paper. We also use this opportunity to fix notation and terminology.

We will occasionally have to consider weights on von Neumann algebras, as opposed to states, but we will only ever encounter faithful normal semifinite, abbreviated \textit{fns}, weights. For such a weight $\psi$ on $M$ one denotes $$\n_\psi:=\{x\in M: \psi(x^*x)<\infty \} \text{ and }\m_{\psi}=\n_\psi^* \n_{\psi}.$$ %$=\{\sum_{i=1,n}a_i^*b_i: n\in \mathbb{N}_{\geq 0} \text{ and } a_i,b_i\in \n_\psi \text{ for all } 1\leq i\leq n \}.$$
In case the weight is understood, but we want to consider its restriction to various subalgebras, we use the notation $\n_M$ for $n_\psi$ and also $\n_{A}$ for $\n_{\psi|_A}$ when $A\subset M$ is a subalgebra.

Recall also that any fns weight $\psi$ on $M$ induces a weight-preserving $1$-parameter group of automorphisms $(\s_t^\psi)_t$ of $M,$ called the \textit{modular automorphism group} of $\psi,$ which encodes the traciality, or lack thereof, of $\psi.$ Explicitly, whenever $x\in M$ is analytic for $(\s_t^\psi)_t$ and $y\in \m_\psi$ the following holds: $\psi(xy)=\psi(y\sigma_{-i}^\psi (x)).$ Related is the centraliser of the weight defined by $$M^\psi=\{x\in M: \psi(xy)=\psi(yx) \text{ for all } y\in \n_\p\cap\n_\p^*\}.$$ In fact, $M^{\psi}$ coincides with the fixed point algebra of $(\s_t^\psi)_t.$ 

Although $(\s_t^\psi)_t$ depends on the choice of the weight $\psi,$ Connes' cocycle theorem (see for example \cite[Ch. VIII, Theorem 3.3]{TakesakiII}) proves modular automorphism groups corresponding to different weights are outer equivalent and therefore composing with the quotient homomorphism $\Aut(M)\to \Out(M)$ yields a canonical homomorphism $\delta_M:\R\to \Out(M),$ called the modular homomorphism of $M.$ In particular, if $M$ happens to be a III$_1$ factor then $\delta_M$ is injective.

Another consequence of Connes' Cocycle Theorem is that the isomorphism class of the crossed product $M\rtimes_{\s_t^\psi}\R$ does not depend on the choice of $\psi.$ One calls this abstract von Neumann algebra the continuous core of $M$ and commonly denotes it by $c(M)$ but we shall write $c_\psi(M)$ when we want to emphasise that we are thinking of the specific realisation of $c(M)$ as the crossed product $M\rtimes_{\s_t^\psi} \R$ - in this case we also denote the copy of $L(\R)$ inside $c_\psi(M)$ by $L_\psi(\R)$ and the canonical unitaries which generate $L_\psi(\R)$ are denoted $\l_t^\psi.$ The algebra $c(M)$ is always semifinite, although one should note, in the realisation $c(M)\cong c_\psi(M)$ the fns tracial weight is not in general the weight dual to $\psi.$ Furthermore, $c(M)$ admits a trace-scaling flow $\y,$ called the dual action of $\R,$ which can be described explicitly by $\y_t(a)=a$ for all $a\in M$ and $\y_t(\l^{\psi}_s)=e^{-ist}\l_s^\psi$ if we realise $c(M)$ as $c_\psi(M).$

By the work of Haagerup \cite{Haagerup1990}, for any automorphism $\a$ of $M$ there is a unique trace-preserving automorphism $c(\a)$ of $c(M)$ which extends $\a$ and commutes with the dual action defined above. If $\a$ fixes $\psi$ then viewing $c(M)$ as $c_\psi(M)$ the automorphism $c(\a)$ is the usual extension of $\a$ to the crossed product, which is trivial on $L_\psi(\R).$

We end the subsection by recording the following easy lemma which will allow us to move between automorphisms of an ambient algebra and automorphisms of a corner -- under the hypothesis of pointwise fixing a certain factorial subalgebra. 

\begin{lemma}\label{LiftsOfAutomorphisms}
    Suppose $(\A,\psi)$ is a von Neumann algebra endowed with a faithful normal semifinite weight and $\mathcal{B}\subseteq \A^\psi$ a von Neumann subalgebra which is also a factor.  Suppose $p\in \mathcal{B}$ is a projection with $0<\psi(p)<\infty$ and consider the corner $(A,\p)=(p\A p,\frac{1}{\psi(p)}\psi(p\cdot p)).$ Then any automorphism $\a_0$ of $(A,\p)$ which fixes $B=p\B p$ pointwise admits a unique extension to an automorphism $\a$ of $(\A,\psi)$ which fixes $\B$ pointwise.  Furthermore, $\a_0$ is inner on $A$ if and only if the extension $\a$ is itself inner on $\A.$ 
\end{lemma}

\begin{proof}
    Using Zorn's Lemma we can find a partition of unity $(p_i)_{i\in I}$ in $\B$ which contains $p$ and consists entirely of projections which are subequivalent to $p.$ Thus, for each $i\in I$ let $v_i\in \B$ be a partial isometry with $v_i^*v_i\leq p$ and $\sum_{i}v_iv_i^*=\sum_i p_i=1.$

    If $\a\in \Aut(\A)$ is indeed an extension of $\a_0$ which fixes $\B$ pointwise then we must have $$\a(x)=\a(\sum_{i,j\in I} v_iv_i^*xv_jv_j^*)=\sum_{i,j\in I}v_i\a_0(v_i^*xv_j)v_j^* \text{ for all } x\in \A$$ which ensures uniqueness.  

    Conversely, for any $\a_0\in \Aut(A,\p)$ which fixes $B$ pointwise, the formula above defines a weight-preserving automorphism of $(\A,\psi)$ which fixes $\B$ pointwise. The explicit formula also makes it clear that $\a$ is inner if and only if $\a_0$ is. 
\end{proof}

\subsection{Intertwining by bimodules}

  We begin by recalling Popa's definition of intertwining-by-bimodules below. 

  \begin{theorem}[\cite{PopaStrongRigidity},\cite{PopaBettiNumbers}]
      Let $(M,\t)$ be a tracial von Neumann algebras, $p\in M$ a non-zero projection and  $A\subseteq pMp,B\subseteq M$  von Neumann subalgebras.  The following are equivalent:
      \begin{enumerate}[label=\alph*)]
          \item The $A$-$B$ bimodule $pL^2(M)$ contains a non-zero subbimodule $\H$ with $\dim(\H_B)<\infty.$  
          \item There exists some $n\in \N_{>0}$ together with a projection $q\in M_n(\C)\otimes B$ and a normal unital *-homomorphism $\theta:A\to q(M_n(\C)\otimes B)q$ as well as a non-zero partial isometry $v\in (M_{1,n}(\C)\otimes pM)q$ satisfying $xv=v\theta(x)$ for every $x\in A.$
          \item There is no sequence of unitaries $(u_i)_{i}$ in $A$ such that $\norm{E_B(xu_iy)}_2\to 0$ for every $x,y\in M.$
          \item The basic construction $\<M,e_B\>$ contains a non-zero finite-trace element $h\in A'\cap \left( p\<M,e_B\>p\right)_+.$
      \end{enumerate}
  If any of the above holds we say a corner of $A$ embeds into $B$ inside $M,$ denoted $A\prec_M B.$ If in fact $Aq\prec_M B$ holds for every projections $q\in A'\cap pMp$ we say $A$ embeds fully into $B$ inside $M$ and write $A\prec_M^f B.$ 
  
  \end{theorem}

 We will, however, need a version of the above notion which is suitable for semifinite von Neumann algebras.% Multiple variants have appeared in the literature throughout the years, beginning with \cite{CyrilChifan} and \cite{CyrilRicard}. Subsequently, \cite{CyrilVaes} and \cite{Ueda12} develop a notion of intertwining where the ambient algebra is not even assumed semifinite, and yet a step further, \cite{Isono14}, \cite{CyrilIsono}, \cite{Ueda16} develop a notion where the two intertwining subalgebras themselves may be of type III. Potentially the most general setting appears in  \cite{CyrilBoutonnet},\cite{Isono19} and \cite{IsonoWeakRelDixmier} where the authors develop a number of characterisations that are new even in the finite setting. We do not, however, need the most general set-up and therefore will be content with Definition \ref{IntertwiningDef} below.
 
 To fix notation, we will generally use calligraphy letters $(\A,\M,\B,\D)$ to denote semifinite von Neumann algebras, whereas regular letters $(A,M,B,D)$ will be reserved for von Neumann algebras endowed with a finite trace. In case $(\M,\Tr)$ is a semifinite von Neumann algebra and $\A\subseteq \M$ a von Neumann subalgebra such that $\Tr|_\A$ remains semifinite we denote by $E_\A:\M\to \A$ (or $E_\A^{\M}$ in case of confusion) the unique $\Tr$-preserving conditional expectation. If this is the case, we can also consider the basic construction $\<\M,e_{\A}\>$ which comes endowed with the dual trace $\Tr_{\<\M,e_\A\>}(xe_\A y)=\Tr_\M(xy)$ for all $x,y\in \n_\M$ and an operator-valued weight $\E_\M^{\<\M,e_\A\>}: \<\M,e_\A \> \to \M$ given by $\E_\M(xe_\A x^*)=xx^*$ - see \cite{HaagerupWeightsI} for more details on operator-valued weights. Below $\Tr_n$ denotes the unnormalised trace on $M_n(\C)$ and for an element $x\in \<\M,e_\A\>_+$ we use $\E_\M(x)<\infty$ to mean $\E_\M(x)\in \M_+.$

\begin{definition}{(\cite[Theorem 2.2, Definition 2.3]{CyrilChifan},\cite[Lemma 2.2]{CyrilRicard} , \cite[Theorem 4.3]{CyrilIsono})}\label{IntertwiningDef}

Let $(\M,\Tr)$ be a semifinite von Neumann algebra. Let $\B\subset \M $ be a von Neumann subalgebra such that $\Tr|_\B$ is still semifinite. Denote by $E_{\B}:\M\to \B$ the unique $\Tr$-preserving conditional expectation. Let $p\in M_n(\C)\otimes \M$ be a projection such that $(\Tr_n\otimes \Tr)(p)<\infty$ and $A\subseteq p(M_n(\C)\otimes\M )p$ be a von Neumann subalgebra. The following conditions are equivalent: 

\begin{enumerate}[label=\alph*)]
    \item There exists a non-zero $\Tr$-finite projection $q\in \B$ such that the $A$-$q\B q$ bimodule $p(\C^n\otimes L^2(\M))q$ contains a non-zero $A$-$q\B q$ subbimodule $\H$ with $\dim(\H_{q\B q})<\infty,$ where we endow $q\B q$ with the trace $\Tr(q\cdot q)/\Tr(q).$ 

\item There is some finite trace projection $q\in M_k(\C)\otimes \B,$ a unital normal *-homomorphism $\theta:A\to q(M_k(\C)\otimes \B)q$ and a non-zero partial isometry $v\in p(M_{n,k}(\C)\otimes \M)q$ such that $av=v\theta(a)$ for all $a\in A.$

    \item There is no sequence $(u_i)_i$ of unitaries in $A$ such that $\norm{E_\B(x^*u_iy)}_2\to 0$ for every $x,y\in M_{n,1}(\C)\otimes \M.$

    \item There exists a non-zero positive element $d\in A'\cap p(M_n(\C)\otimes \< \M,e_\B\>)p$ such that $(\id\otimes \E_\M)(d)<\infty.$

\end{enumerate}
    
    If any of the above holds we say a corner of $A$ embeds into $\B$ inside $\M$ and we denote this by $A\prec_\M \B.$

\end{definition}

\begin{remark}
%\begin{enumerate}[a)]
%\item
Note that in the formulations of \cite{CyrilChifan,CyrilRicard,CyrilIsono}, the definition of $A\prec _\M \B$ assumes $A$ to be a (not necessarily unital) subalgebra of $\M,$ rather than an amplification. The difference is mostly notational, however, since $A\prec_\M \B$ in the setting of Definition \ref{IntertwiningDef} above is equivalent to $A\prec_{M_n(\C)\otimes \M} \C\otimes \B$ in the sense of \cite{CyrilChifan, CyrilRicard,CyrilIsono}.
\end{remark}
    
Let us also make the following technical, but easy remark: 

\begin{remark}{\label{IntertwiningRemarkFactors}}
    Suppose the projection $p$ in Definition \ref{IntertwiningDef} actually lives in $\B$ which we furthermore assume to be a factor. Then, $A\prec_\M \B$ implies $A\prec_{p\M p}p\B p$ where now the intertwining can be understood in the usual sense. Indeed $A\prec_\M \B$ provides a normal unital *-homomorphism $\theta:A\to q(M_n(\C)\otimes \B)q$ and a non-zero partial isometry $v\in (M_{1,n}(\C)\otimes p\M)q$ with $xv=v\theta(x)$ for all $x\in A.$  If need be, we can view $q(M_n(\C)\otimes \B)q$ as a corner of some $M_m(\C)\otimes \B$ with $m$ large enough to ensure $(\Tr_n\otimes \Tr)(q)\leq (\Tr_m\otimes \Tr)(1_{M_m(\C)}\otimes p).$ Since $\B$ is a factor and $p\in \B$ we find some unitary $u\in M_m(\C)\otimes \B$ such that $uqu^*\leq 1_{M_m(\C)}\otimes p$ so replacing $v$ by $v u^*$ and $\theta$ by $\Ad(u)\circ \theta$ we find $A\prec_{p\M p}p\B p$.
\end{remark}

We will also need to adapt the notion of commuting squares introduced by Popa:

\begin{definition}{\cite{PopaSubfactors}}
    Suppose $(\M,\Tr)$ is a semifinite von Neumann algebra and $\B,\D\subset \M$ von Neumann subalgebras with $\A=\B\cap \D$ such that $\Tr|_\A$ remains semifinite. We say $\B$ and $\D$ form a commuting square with $\A$ inside $\M$ if $E_\B\circ E_\D=E_\D\circ E_\B=E_\A.$ If furthermore the linear span of $\n_\B \n_\D$ is $\norm{\cdot}_{2,\Tr}$-dense in $\n_\M$ we say the square is non-degenerate. 
\end{definition}

With the appropriate definitions the result in \cite[Lemma 2.2 a)]{DonvilVaes} still holds: 

\begin{lemma}{\cite[Lemma 2.2 a)]{DonvilVaes}}\label{Milan'sLemma}
    Suppose $(\M,\Tr)$ is a semifinite von Neumann algebra, $\B,\D\subset \M$ von Neumann subalgebras such that $\Tr|_\A$ remains semifinite where $\A=\B\cap \D.$ Assume $\B$ and $\D$ form a non-degenerate commuting square with $\A$ inside of $\M$  and let $p\in M_n(\C)\otimes \A$ be a $\Tr_n\otimes \Tr$-finite projection together with a von Neumann subalgebra $P\subset p(M_n(\C)\otimes \B)p.$ Then, $P\prec_\M \D$ if and only if $P\prec_\B \A.$
\end{lemma}

\begin{proof}
     The non-degenerate commuting squares assumption precisely means the map $$\n_\B\otimes \n_\D\ni x\otimes y\mapsto xy\in \n_\M$$ induces a unitary equivalence between the $\B-\D$ bimodules $L^2(\B)\otimes_\A L^2(\D)$ and $ L^2(\M).$ As such, we find a normal unital embedding $\<\B,e_\A\>\overset{\iota}\hookrightarrow \<\M,e_\D\>$ which is given by $xe_\A y\mapsto xe_\D y$ for every $x,y\in \B.$      This shows that the embedding is trace-preserving and at the same time intertwines the canonical operator valued weights on the two basic constructions, in the sense that the first diagram below commutes, where the bottom arrow is the inclusion of $\B$ in $\M.$ 

\[\begin{tikzcd}
	{\<\B,e_\A\>} && {\<\M,e_\D\>} && {\<\B,e_\A\>} && {\<\M,e_\D\>} \\
	\B && \M && \B && \M
	\arrow[hook, from=1-1, to=1-3]
	\arrow["{\E_\B^{\<\B,e_\A\>}}"', from=1-1, to=2-1]
	\arrow["{\E_\M^{\<\M,e_\D\>}}", from=1-3, to=2-3]
	\arrow["{\E_\B^{\<\B,e_\A\>}}"', from=1-5, to=2-5]
	\arrow["{E^{\<\M,e_\D\>}_{\<\B,e_\A\>}}"', two heads, from=1-7, to=1-5]
	\arrow["{\E_\M^{\<\M,e_\D\>}}", from=1-7, to=2-7]
	\arrow[hook, from=2-1, to=2-3]
	\arrow["{E^\M_\B}", two heads, from=2-7, to=2-5]
\end{tikzcd}\]
Furthermore, \cite[Remark 2.4, Theorem 2.7]{HaagerupWeightsI} show the compositions $\E_\B^{\<\B,e_\A\>}\circ E_{\<\B,e_\A\>}^{\<\M,e_\D\>}$ and $E_{\B}^\M\circ \E_{\M}^{\<\M,e_\D\>}$ must agree as they both provide the unique f.n.s trace-preserving operator valued weight from $\<\M,e_\D\>$ onto $\B.$ This is summarised in the second diagram above. 

Consequently, using part $d)$ in Definition \ref{IntertwiningDef} we see that if $d\in P'\cap p(M_n(\C)\otimes \<\B,e_\A\>)p$ is a positive element witnessing $P\prec_\B \A$ then viewing $d$ as an element of $p(M_n(\C)\otimes \<\M,e_\D\>)p,$ it also witnesses $P\prec_\M\D$ and conversely, if $d\in P' \cap p(M_n(\C)\otimes \<\M,e_\D\>) p$ is positive and witnesses $P\prec _\M\D$ then $(\id_{M_n(\C)}\otimes E^{\<\M,e_\D\>}_{\<\B,e_\A\>})(d)$ remains positive and witnesses $P\prec_\B\A.$

     % https://q.uiver.app/#q=WzAsNCxbMCwwLCJcXDxcXEIsZV9cXEEgXFw+Il0sWzIsMCwiXFw8XFxNLGVfXFxEIFxcPiJdLFswLDIsIlxcQiJdLFsyLDIsIlxcTSJdLFswLDEsIlxcaW90YSJdLFswLDIsIlxcRV9cXEJee1xcPFxcQixlX1xcQVxcPn0iLDJdLFsxLDMsIlxcRV9cXE1ee1xcPFxcTSxlX1xcRFxcPn0iXSxbMiwzXV0=

\end{proof}

\subsection{Coinduction}\label{DefCoinduction}

We recall here the construction of a coinduced action, which is our engine for turning centraliser groups into outer automorphism groups. Throughout the paper we use the following notation: whenever $(A_i,\p_i)_{i\in I}$ is a countable family of von Neumann algebras endowed with faithful normal states and $(A,\p)=\otimes_{i\in I}(A_i,\p_i)$ their tensor product, we define for each $i\in I$ the map $\pi_i:(A_i,\p_i)\to (A,\p)$ which gives the canonical embedding of $A_i$ as the $i^{\text{th}}$ tensor factor of $A.$ In case all $(A_i,\p_i)$ coincide with some $(A_0,\p_0)$ we will also use the notation $A_F$ to denote the canonical copy of $(A_0,\p_0)^{\tens F}$ inside $(A_0,\p_0)^{\tens I}$ whenever $F$ is a subset of $I.$

\begin{definition}\label{DefCoinduction}
    
Suppose $\G$ is a countable discrete group and $\L\leq \G$ a subgroup which acts by state-preserving automorphisms on a von Neumann algebra: $\L\overset{\beta}\acts (A_0,\p_0).$ Let $I=\faktor{\G}{\L}$ denote the set of left cosets of $\L$ in $\G$ and construct the tensor product $(A,\p)=(A_0,\p_0)^{\otimes I}.$ Then, up to isomorphism, there is a unique action $\a$ of $\G$ on $(A,\p)$ such that $(\a_g\circ \pi_i)(A_0)=\pi_{gi}(A_0)$ and $\a_h\circ \pi_{\L}=\pi_\L\circ \beta_h$ for all $g\in \G,h\in \L$ and $i\in I.$ We call $\a$ the coinduction of $\beta$ to $\G$ and denote by $M(A_0,\p_0,\L\leq \G, \b)$ the unambiguously defined crossed product $(A,\p)\rtimes_\a \G=:M(A_0,\p_0,\L\leq \G,\beta).$ We will abuse notation and still denote by $\p$ the state on $A\rtimes_\a \G$ which extends the state $\p$ on $A$ and when there is no danger of confusion we simply denote $M(A_0,\p_0,\L\leq \G,\b)$ by $(M,\p).$   

\end{definition}

The following remark is meant to clarify the role of the coinduction construction in our argument: 

\begin{remark}\label{Remark:AutToOut}
Suppose $(A_0,\p_0), \L\leq \G$ and $\beta$ are as in Definition \ref{DefCoinduction} above. 
    \begin{enumerate}[label=\alph*)]
        \item If $A_0$ is a III$_1$ factor then $A$ is also a III$_1$ factor and Proposition \ref{PropActionIsOuter} below ensures that under mild assumptions the same is true for $(M,\p)=M(A_0,\p_0, \L\leq \G,\beta).$ Note there is a canonical identification $c_\p(M)=c_\p(A)\rtimes_{c_\p(\a)}\G$
        \item Whenever $\theta_0\in \Aut(A_0,\p_0)$ is a state preserving automorphism of $(A_0,\p_0),$ it induces an automorphism $\theta$ of $A$ via $\theta\circ \pi_i=\pi_i\circ \theta_0$ for all $i\in I.$ If $\theta_0$ commutes with the action $\beta$ then $\theta$ commutes with the coinduced action $\a$ and therefore defines an automorphism of $M=M(A_0,\p_0,\L\leq \G, \beta)$ by acting trivially on $L(\G).$ As such, we find a map $\Psi:\Aut(A_0,\p_0)^\beta\to \Aut(M)$ and composing with the quotient map $q:\Aut(M)\to \Out(M)$ we obtain a continuous group homomorphism $\Phi:\Aut(A_0,\p_0)^\b\to \Out(M).$ We will prove that under suitable assumptions $M$ is full and $\Phi$ is a topological isomorphism.
    \end{enumerate}
\end{remark}

The following is an easy adaptation of the argument from \cite[Theorem 1]{SakOuter} which ensures we are indeed constructing a III$_1$ factor.

\begin{proposition}\label{PropActionIsOuter}
    Suppose $(A_0,\p_0), \L\leq \G$ and $\b$ are as in Definition \ref{DefCoinduction}. Assume furthermore that $(A_0,\p_0)$ is a type III factor and that $\L$ contains no non-trivial normal subgroup of $\G.$ Then
    \begin{enumerate}[label=\alph*)]
        \item The coinduced action of $\G$ on $A$ is outer.
        \item If $A_0$ is of type III$_1$ then the action $ \G\overset{c(\a)}\acts c(A)$ is also outer. 
    \end{enumerate} 
    Consequently, if $A_0$ is a III$_1$ factor then $c(A)$ is irreducible in $c(M)$  and $M$ is a III$_1$ factor. 
\end{proposition}

\begin{proof}
For part $a)$ we proceed as in \cite[Theorem 1]{SakOuter} and argue that if some $\a_g$ with $g\neq e$ was inner then in fact every automorphism of $A_0$ would be inner. Indeed, the assumption that $\L$ contains no non-trivial normal subgroup of $\G$ ensures the action of $\G$ on $I=\faktor{\G}{\L}$ is faithful. Therefore, for every $g\in \G\setminus\{e\}$ there is some $i\in I$ with $gi\neq i.$

       Thus, assume $\a_g$ was inner for some $g\neq e$ and fix $i$ as above. Note for any automorphism $\theta_0$ of $A_0$ we can define an automorphism $\theta_i$ of $(A,\p)=(A_0,\p_0)^{\tens I}$ by $\theta_i\circ \pi_i=\pi_i\circ \theta_0$ and $\theta_i\circ \pi_j=\pi_j$ for all $j\neq i.$ Since $\Inn(A)$ is a normal subgroup of $\Aut(A),$ if $\a_g$ is inner then so is $\a_{g^{-1}}\theta_i^{-1}\a_g\theta_i$ and by direct computations one has $\a_{g^{-1}}\theta_i^{-1}\a_g\theta_i\circ \pi_i=\pi_i\circ \theta_0.$ By \cite[Corollary 1.14]{KallmanOuter} this means $\theta_0$ is inner, contradicting for example \cite[Theorem 1.3.4]{ConnesInvariants}.

\bigskip 

For $b)$ note if $A_0$ is a III$_1$ factor then so is $A$ and invoking \cite[Ch. XII, Lemma 6.13 and Lemma 6.14]{TakesakiII} we see that for an automorphism $\theta$ of $A$ its extension to the core $c_\p(\theta)$ is inner if and only if there is some $t\in \R$ such that $\theta\circ \s_t^\p$ is inner on $A.$ Since $\sigma_t^\p$ satisfies $\s_t^\p\circ \pi_i=\pi_i\circ \s_t^{\p_0}$ for every $t\in \R$ and $i\in I$ the same reasoning as in part $a)$ above applies to $\a_g\circ \sigma_t^\p$ for all $g\neq e$ and $t\in \R$ proving such an automorphism cannot be inner on $A.$  This proves part $b).$

\bigskip

The last assertion follows from part $b)$ once we recall $c_\p(M)=c_\p(A)\rtimes_{c_\p(\a)}\G$ 
\end{proof}

We also record here the following variation of \cite[Lemma 4.2]{Vae08} which allows us to control quasi-normalisers. The proof follows exactly the same lines as \cite{Vae08} so we do not repeat it here. Note by $\Stab(F)$ below we mean the elements $g\in \G$ with $gi=i$ for all $i\in F$ while $\Norm(F)$ is the set of all $g$ satisfying $gF=F$ and the quasi-normaliser $QN_M(P)$ of a subalgebra $P$ inside $M$ is the set of all $x\in M$ for which there exist $y_1,y_2,...,y_n\in M$ and $z_1,z_2,...,z_m\in M$ respectively satisfying $xP\subseteq \sum_{i}Py_i$ and $Px\subset \sum_jz_jP.$

\begin{lemma}\label{Filtrations and QuasiNormalisers}
    Suppose $(A_0,\p_0),\L\leq \G$ and $\beta$ are as in Definition \ref{DefCoinduction} and assume $A_0$ has separable predual. Construct $(M,\p)=M(A_0,\p_0,\L\leq \G,\beta)$ and let $c_\p(M)$ be its continuous core. Assume $P\subseteq p(M_n(\C)\otimes c_\p(M))p$ is a von Neumann subalgebra for some non-zero projection $p\in M_n(\C)\otimes c_\p(M)$ with $(\Tr_n\otimes \Tr)(p)<\infty$ such that there exists some finite  subset $F\subseteq I$ with $P\prec_{c_\p(M)}c_\p(A_F)$ but for every $F'\subsetneq F$ we have $P\nprec_{c_\p(M)} c_\p(A_{F'}).$ Then, the quasi-normaliser of $P$ in $p(M_n(\C)\otimes c_\p(M)) p$ satisfies $$\text{QN}_{p(M_n(\C)\otimes c_\p(M))p}(P)''\prec_{c_\p(M)} c_\p(A)\rtimes \text{Stab}(F).$$  
\end{lemma}

%% file: CentraliserGroups.tex
As explained in the introduction, the process of realising a group as an outer automorphism group of a von Neumann algebra passes through realising it as a centraliser group first. We extend here the definition given in \cite{VaesLocCompactGroups}. 

\begin{definition}\label{CentralisersDefinition}
\begin{enumerate}[label=\alph*)]
    \item We say a Polish group $G$ is a centraliser group of finite type if there exists a tracial von Neumann algebra $(P,\t)$ with separable predual and a group of trace-preserving automorphisms $H$ of $(P,\t)$ such that $G$ is topologically isomorphic to the centraliser $\Aut(P,\t)^H$ of $H$ inside the group of all trace-preserving automorphisms of $(P,\t).$ If this is the case we say $G$ is realised on $(P,\t)$.
    \item We say an $\R$-group $(G,\delta)$ is a centraliser group of type III$_1$ if there exists a separable-predual factor $A$ of type III$_1$ together with a faithful normal state $\p$ and a countable group $H$ of state-preserving automorphisms of $(A,\p)$ such that the $\R$-groups $(G,\delta)$ and $(\Aut(A,\p)^H,\sigma^{\p})$ are isomorphic. If this is the case we say $(G,\delta)$ is realised on $(A,\p).$   
\end{enumerate}
\end{definition}

We remark that we've not asked for $P$ in part $a)$ above to be a factor as to ensure the definition obviously extends the notion of centraliser group from \cite{VaesLocCompactGroups}. We would like to know however that such groups can in fact be realised on II$_1$ factors, which is roughly the content of the proposition below.

\begin{proposition}\label{PropositionFiniteCentralisers}
    If $G=\Aut(P,\tau)^H$ is a centraliser group of finite type then we can find a II$_1$ factor $(\tilde{P},\tilde{\t})$ and a subgroup $\tilde{H}\leq \Aut(\tilde{P},\tilde{\tau})$ such that $G$ is isomorphic as a Polish group to $\Aut(\tilde{P},\tilde{\tau})^{\tilde{H}}$ and furthermore, the fixed point algebra $\tilde{P}^G$ has trivial relative commutant in $\tilde{P}.$ Moreover, if $P$ was hyperfinite, we can also choose $\tilde{P}$ hyperfinite. 
\end{proposition}

\begin{proof}
       Choose any non-trivial icc group $\G$ without non-trivial characters, e.g. $\G=A_{\infty},$ and define $(\tilde{P},\tilde{\tau})$ as the crossed product $(P,\t)^{\tens \G}\rtimes (\Gamma\times \Gamma)$ with $\G\times \G$ acting by left-right Bernoulli shifts: $(g,h)\pi_{k}(x)=\pi_{gkh^{-1}}(x)$ for every $x\in P.$  Then $\G\times \G$ is icc itself which ensures the relative commutant $L(\G\times \G)'\cap \tilde{P}$ is the fixed point subalgebra of $(P,\t)^{\tens \G}$ under the left-right $\G\times \G$ action. However, the action of $\G\times \G$ on $\G$ has infinite orbits so this fixed point subalgebra is trivial. Therefore, $L(\G\times \G)$ is irreducible in $\tilde{P}$ and in particular $\tilde{P}$ is a factor.
       
       Furthermore, there is a continuous injective homomorphism $\Phi:\Aut(P,\tau)\to \Aut(\tilde{P},\tilde{\t})$  defined by  $\Phi_\a\circ \pi_g=\pi_g\circ \a \text{ for all } g\in \G$  and $\Phi_\a|_{L(\G\times \G)}=\id_{L(\G\times \G)}.$ Defining $\tilde{H}$ to be the subgroup of $\Aut(\tilde{P},\tilde{\t})$ generated by $\Phi(H)$ and $\{\Ad(u_{(g,h)}):g,h\in \G\}$ we claim $\Aut(\tilde{P},\tilde{\t})^{\tilde{H}}=\Phi(G),$ with one inclusion being trivial.

    For the reverse inclusion observe first if $\theta\in \Aut(\tilde{P},\tilde{\t})$ commutes with $\Ad(u_{(g,h)})$ for every $g,h\in \G$ then $u_{g,h}^*\theta(u_{g,h})\in \Z(\tilde{P})=\C1_{\tilde{P}}$ for all $g,h\in \G.$ Since $\G$ has no non-trivial characters, we find that $\theta|_{L(\G\times \G)}=\id_{L(\G\times \G)}.$ In particular, $\theta$ globally preserves $L(\Lambda)$ where $\Lambda=\{(g,g):g\in \G\}$ is the diagonal subgroup, and therefore $\theta$ also globally preserves the relative commutant $L(\Lambda)'\cap \tilde{P}$. Since $\G$ is icc, $\Lambda$ is co-icc in $\G\times \G$ - that is, the conjugation action of $\L$ on $(\G\times \G)\setminus\{e_{\G\times \G}\}$ has infinite orbits - ensuring $L(\Lambda)'\cap \tilde{P}$ is the fixed point subalgebra of $(P,\t)^{\tens \G}$ under the action of $\Lambda.$ Since $\L\acts (\G\setminus \{e_\G\})$ itself has infinite orbits, this fixed point subalgebra is precisely $\pi_e(P)$ itself. Then, because $\theta$ commutes with every $\Ad(u_{(g,e)})$ it follows that each $\pi_g(P)$ is globally invariant under $\theta$ and $\theta\circ \pi_{g}=\pi_g\circ \theta_e$ where $\theta_e=\theta|_{\pi_e(P)}.$ This is to say $\theta=\Phi(\theta_e)$ so finally if $\theta$ also commutes with $\Phi(H)$ shows indeed $\theta\in \Phi(G).$

    Since $\Aut(\tilde{P},\tilde{\t})^{\tilde{H}}$ is a Polish group, the Open Mapping Theorem for Polish groups ensures us the corestriction $\Phi:G\to \Aut(\tilde{P},\tilde{\tau})^{\tilde{H}}$ is a topological isomorphism. The fixed point algebra $\tilde{P}^{\Phi(G)}$ contains $L(\G \times \G)$ and is therefore irreducible in $\tilde{P}.$ Moreover, since we may choose $\G$ above to be amenable we note if $P$ was a hyperfinite von Neumann algebra then $\tilde{P}$ remains hyperfinite itself. 
\end{proof}

We will need the following lemma which controls relative commutants. We expect this will be known to experts but we include a proof for convenience.  

\begin{lemma}\label{LemmaCommutators}
    Suppose $G\overset{\a}{\acts}M$ and $G\overset{\b}\acts N$ are actions of a second countable locally compact group on two separable-predual von Neumann algebras $M$ and $N$ and construct the crossed product $(M\tens N)\rtimes G$ for the product action $G\overset{\a\otimes \b}\acts M\tens N.$ Assume $\a$ is faithful and the fixed point algebra $M^\a$ has trivial relative commutant in $M.$ Then, the relative commutant of $M$ inside $(M\tens N)\rtimes G$ is precisely $N.$ 
\end{lemma}

\begin{proof}
    Suppose $M$ and $N$ are faithfully represented on some separable Hilbert space $\H$ and $\K$ and endow $G$ with a choice of right Haar measure $\mu_G.$ Let us realise the crossed product $(M\tens N)\rtimes G$ as acting on $\H\otimes \K \otimes L^2(G)\cong L^2(G,\H\otimes \K)$ via $$[\pi_{a}(\xi)](g)=[(\a_g\otimes\b_g)(a)]\xi(g) \text{ and } [\pi_g(\xi)](h)=\xi(hg) \text{ for all } g,h\in G, \xi \in L^2(G,\H\otimes \K) \text{ and } a\in M\tens N.$$

    Noting in particular $\pi\left((M\tens N)\rtimes G\right)\subseteq M\tens N\tens B(L^2(G))$ and  $\pi_{x\otimes 1}=x\otimes 1\otimes 1$ for every $x\in M^\a$ the fact that  $(M^\a)$ has trivial relative commutant in  $M$ leads to $$\pi(M'\cap (M\tens N)\rtimes G)\subseteq 1\otimes N\tens B(L^2(G)).$$

    Nevertheless, if $T\in 1\otimes N\tens B(L^2(G))$ then for any $S\in M\tens N\tens B(L^2(G))$ and any normal linear map $\y:M\to M$ we have $T\circ (\y\otimes \id\otimes \id)(S)=(\y\otimes \id\otimes \id)(TS).$ In particular, if $T\in 1\otimes N\tens B(L^2(G))$ commutes with $\pi(M)$ then $T$ commutes with $(\w\otimes \id\otimes \id)(\pi_{x\otimes 1})$ for all $x\in M$ and $\w\in M_*.$ In turn, viewing $\pi_{x\otimes 1}$ as the direct integral of $\a_g(x)\otimes 1_N$ over $(G,\mu)$ we see in fact the $(\w\otimes\id \otimes \id)(\pi_{x\otimes 1})$ coincides with the operator $1\otimes 1\otimes f_{x,\w}$ where $f_{x,\w}\in L^\infty(G)$ is given by $f_{x,\w}(g)=\w(\a_g(x)).$ Moreover, as $M_*$ separates the points of $M$ and $\a$ is faithful we see the family $(f_{x,\w})$ separates the points of $G$ and therefore the von Neumann algebra it generates is precisely $L^\infty(G).$ As such we find in fact $$\pi(M'\cap (M\tens N)\rtimes G)\subseteq 1\otimes N\tens L^\infty(G).$$

    Finally, we consider also the left action of $G$ on $L^2(G,\H\otimes \K)$ given by $\l_g(\xi)(h)=\Delta(g)^{-\frac{1}{2}}\xi(g^{-1}h)$ where $\Delta:G\to (0,\infty)$ is the modular function of $G,$ defined so that $\mu_G(gA)=\Delta(g)\mu_G(A)$ for all $g\in G$ and measurable subset $A\subseteq G.$ By construction, the action of $G$ on $M\tens N\tens B(L^2(G))$ given by $\a_g\otimes \b_g\otimes  \Ad(\l_g)$ fixes $(M\tens N)\rtimes G$ pointwise\footnote{In fact $(M\tens N)\rtimes G$ is precisely the fixed point algebra of this action.}. However, if $T\in 1\otimes N\tens L^\infty(G)\cong L^\infty(G,N)$ we can view it as a measurable map $G\ni g\mapsto T_g\in N$ and $[\a_g\otimes \b_g\otimes \Ad(\l_g)](T)=T$ shows for every $g\in G$ the equality $T_{gh}=\b_g(T_h)$ holds $\mu_G$-a.e. in $h.$ 

    To conclude, consider the set $X=\{(g,h)\in G\times G: T_{gh}=\b_g(T_h)\}$ and note this is measurable - for example because it is the preimage of the diagonal in $N\times N$ under the measurable map $G\times G\ni (g,h)\mapsto (T_{gh},\b_g(T_h))\in N\times N$ while $N$ having separable predual shows precisely $N$ is countably separated as a measure space so that the diagonal in $N\times N$ is indeed measurable. Since for every $g\in G$ the fibre $X^{g}=\{h:(g,h)\in X \}$ is conull in $G,$ Fubini's Theorem shows $X$ is conull in $G\times G$ so by another application of Fubini we find some $h\in G$ such that $X_h=\{g\in G:(g,h)\in X\}$ is measurable and conull in $G.$ Defining $y=\b_{h^{-1}}(T_h)\in N$ we then find $T_g=\b_g(y)$ holds $\mu_G$-a.e. in $g,$ which is precisely to say that in the tensor product picture $T\in M\tens N\tens B(L^2(G))$ we have $T=\pi_{1\otimes y}\in \pi(N).$

\end{proof}

We are now ready to prove Theorem \ref{TheoremCentralisers}. 

\begin{proof}[Proof of Theorem \ref{TheoremCentralisers}]
Use Proposition \ref{PropositionFiniteCentralisers} to realise $G$ as $\Aut(P,\t)^H$ for some II$_1$ factor $(P,\tau)$ with $(P^G)'\cap P=\C1$ and some subgroup $H\leq \Aut(P,\t),$ keeping in mind that if $G$ as an abstract centraliser of finite type could be realised on a tracial hyperfinite von Neumann algebra then $P$ itself can be chosen hyperfinite.

Choose any III$_1$ factor $Q$ which admits a faithful normal state $\mu$ with irreducible centraliser - such as the hyperfinite III$_1$ factor - and construct the tensor product $P\otimes Q$ together with the state $\t\otimes \mu.$ Viewing $\delta:\R\to Z(G)$ as an action of $\R$ on $P$ we construct the crossed product $\mathcal{A}=(P\tens Q)\rtimes_{\delta(-t)\otimes \sigma_t^\mu} \R$ which we endow with the weight $\psi$ dual to $\t\otimes \mu.$  We claim first of all this is a III$_1$ factor. 

Indeed, using \cite[Ch. X, Theorem 1.17]{TakesakiII} we compute the modular automorphism group of $\psi$ to find $\s_t^\psi$ is given by $\id\otimes \s_t^\mu$ on $P\tens Q$ and is trivial on  $L(\R).$ We can then construct the continuous core $$c(\A)=(P\tens Q)\rtimes_{(\delta(-t)\otimes \s_t^\mu, \id\otimes \s_t^{\mu})}(\R\times \R)$$ and note the group automorphism $\theta:\R\times \R\ni (s,t)\mapsto (-s,s+t)$ extends to an isomorphism $$\Theta:c(\A)\to (P\tens Q)\rtimes_{(\delta(t)\otimes \id, \id\otimes \s_t^\mu)}(\R\times \R)\cong (P\rtimes_{\delta(t)}\R)\tens (Q\rtimes_{\s_t^\mu}\R).$$

Since $P^G$ and therefore also $P^\delta$ are irreducible in $P$ and $\delta:\R\to Z(G)\leq \Aut(P,\t)$ is injective, Lemma \ref{LemmaCommutators} above applies to show $P\rtimes_{\delta(t)}\R$ is a factor. Since $Q$ itself was a III$_1$ factor this shows $c(\A)$ is a factor and therefore $\A$ itself is a III$_1$ factor. 

Now we endow $\A$ with a different weight. Firstly, $\A\ni x\lambda_t\mapsto (\t\otimes \mu)(x)\lambda_t\in L(\R)$ provides a faithful normal conditional expectation $E$ satisfying $\psi=\Tr\circ E$ where $\Tr$ is the canonical fns tracial weight on $L(\R).$ If $H$ is the self-adjoint generator of the one-parameter group $(\lambda_t)_t$ acting on $L^2(\R)$ and $h=e^{-H}$ then \cite[Ch. VIII, Lemma 2.8]{TakesakiII} allows us to construct the fns weight\footnote{We do not need it but we remark $\tilde{\psi}_0$ can be explicitly described by identifying $L(\R)$ with $L^\infty(\R)$ via the Fourier transform. Then, the weight $\tilde{\psi}_0$ becomes integration against the measure $e^{2\pi t}dt.$} $\tilde{\psi}_0=(\Tr)_{h},$ defined on $L(\R),$ with modular automorphism group $\sigma_t^{\tilde{\psi}_0}=\Ad(\lambda_t^*)$ by virtue of \cite[Ch. VIII, Theorem 2.11]{TakesakiII}. We extend this weight to $\A$ by setting $\tilde{\psi}=\tilde{\psi}_0\circ E$ and note we still have $\sigma_t^{\tilde{\psi}}=\Ad(\lambda_t^*)$ due to \cite[Ch. IX, Corollary 4.22 ii)]{TakesakiII}. Thus, the modular automorphism group of $\tilde{\psi}$ is given by $\delta(t)\otimes\id$ on $P\tens Q$ and it is trivial on $L(\R).$ Since $\tilde{\psi}$ is by construction semi-finite on $L(\R)$ we can choose a projection $p\in L(\R)$ with $0<\tilde{\psi}(p)<\infty$ and define the III$_1$ factor, now endowed with a faithful normal state, $(A,\p)=(p\A p, \frac{1}{\tilde\psi(p)}{\tilde\psi(p\cdot p)}).$

%Now we endow $\A$ with a different weight: viewing $\A$ as acting on its standard form $L^2(\A)=L^2(P)\otimes L^2(Q)\otimes L^2(\R)$, let $h$ be the infinitesimal generator of the $1$-parameter group of unitaries $\R\ni t\mapsto \l_t^*\in \U(L^2(\R)),$ viewed as an unbounded operator on $L^2(\R)$ and let $H=1\otimes 1\otimes e^{h}$ the corresponding unbounded operator on $L^2(\A).$ Note by construction $h$ is closed, self-adjoint, non-singular, and affiliated with $L(\R)$ so that $H$ itself is self-adjoint positive non-singular and, in particular, affiliated to $\A^\psi.$  Then, \cite[Lemma 2.8, Ch. VIII]{TakesakiII} allows us to construct the faithful normal semifinite weight $\tilde{\psi}=\psi_H$ on $\A,$ whose restriction to $L(\R)$ is by construction $(\psi|_{L(\R)})_{e^h}$ and therefore remains itself semi-finite - note $\psi|_{L(\R)}$ is semi-finite by construction. Employing \cite[Theorem 2.11, Ch. VIII]{TakesakiII} we compute the modular automorphism group of $\tilde{\psi}.$ 

To show that we can recover $G$ as the centraliser of a subgroup of $\Aut(A,\p)$ note any automorphism of $P$ which commutes with $\delta$ extends canonically to an automorphism of $\A$ by acting trivially on $Q\rtimes \R.$  Note then such an extension preserves the weight $\psi$ by construction, but also preserves the unbounded operator $H$ defined above since it fixes $L(\R)$ pointwise. As such, it also fixes the new weight $\tilde{\psi}$ and in fact descends to a state-preserving automorphism of $(A,\p).$ Thus, we find first an extension map $\Psi:\Aut(P,\t)^\delta\to \Aut(\A,\tilde{\psi})$ which after compressing by $p$ yields a continuous group homomorphism $\Phi:\Aut(P,\t)^\delta\to \Aut(A,\p)$ which by construction satisfies $\Phi(\delta(t))=\sigma_t^\p$ for every $t\in \R$ and furthermore $\Phi$ is injective by Lemma \ref{LiftsOfAutomorphisms}. We define now $\tilde{H}\leq \Aut(A,\p)$ as the subgroup generated by $\Phi(H)$ together with $\{ \Ad(u): u\in \U(pc(Q)p)\}$ and claim $\Phi(G)$ is precisely $\Aut_{\tilde{H}}(A,\p),$ with one inclusion being obvious.

For the converse, suppose $\a_0\in \Aut_{\tilde{H}}(A,\p).$ Then in particular $u^*\a_0(u)\in \C1$ for every unitary $u\in pc(Q)p.$ However, this means $\U(pc(Q) p)\ni u\mapsto \p(u^*\a_0(u))\in \mathbb{T}$ is a $1$-dimensional representation of the unitary group $\U(pc(Q)p)$ and must therefore be trivial by \cite[Theorem 1]{KadisonUnitaryGroups}. By Lemma \ref{LiftsOfAutomorphisms} there is a unique $\tilde{\psi}$-preserving lift $\a$ of $\a_0$ to $\A$ which also fixes $c(Q)$ pointwise. Lemma \ref{LemmaCommutators} then ensures $\a$ globally preserves $P,$ proving $\a$ lies in the image of $\Psi.$ Furthermore, for any $h\in H,$ both $\a$ and $\Psi(h)\circ \a\circ \Psi(h)^{-1}$ are $\tilde{\psi}$-preserving lifts of $\a_0$ which fix $c(Q)$ pointwise, therefore uniqueness of $\a$ proves it commutes with $\Psi(H)$ so that $\a\in \Psi(G)$ and $\a_0\in \Phi(G)$ follows. Thus, $\Phi$ implements a continuous bijective homomorphism between the Polish groups $G$ and $\Aut_{\tilde{H}}(A,\p)$ which must therefore be an isomorphism of topological groups. This proves the first assertion in the theorem. The second follows from the second part of \ref{PropositionFiniteCentralisers} and the fact that $Q$ above may be chosen injective itself.

\end{proof}

%% file: OuterAutomorphismComputation.tex
This section formulates an abstract framework which allows us to carry out the computation of the outer automorphism group of certain III$_1$ factors obtained via coinduction. We list below a set of assumptions on the initial data $(A_0,\p_0,\L\leq \G, \b).$ We  have in fact two sets of assumptions which facilitate this computation: we assume in both cases \ref{Assumption:DichotomyHolds}-\ref{Assumption:InnerAutOfGrp} below and either \ref{Assumption:InjectiveBase} or \ref{Assumption:PropertyT}. Using the Cocycle Superrigidity Theorem from Section \ref{Section:CocycleSuperrigidity}, we show the map $\Phi$ from  \ref{Remark:AutToOut} $b)$ is surjective.  

For assumption \ref{Assumption:DichotomyHolds} below recall from \cite{CowlingHaagerup} a countable discrete group $\G$ is called weakly amenable if it admits a sequence $(\p_n)_n$ of finitely supported functions $\p_n:\G\to \C$ which converge pointwise to $1$ and furthermore satisfy $\sup_n \norm{\p_n}_{\text{cb}}<\infty,$ where $\norm{\p_n}_\text{cb}$ is the completely bounded norm of the associated multiplier on $L(\G)$ defined by $u_g\mapsto \p_n(g)u_g.$ Also recall from \cite{Brown-Ozawa} the group $\G$ is called bi-exact if it admits a map $\mu:\G\to \text{Prob}(\G)$ satisfying $$\lim_{k\to \infty}\norm{\mu(gkh)-g\mu(h)}_1\to 0 \text{ for all } g,h\in \G.$$

\begin{assumptionlist}\label{Assumptions}

    \item\label{Assumption:InjectiveBase} $A_0$ is hyperfinite.

    \alternativeitem{A1'}{Assumption:PropertyT} The centraliser $A_0^{\p_0}$ contains a II$_1$ factor $P_0$ with property $(T)$ which is regular in $A_0$ and furthermore $\G$ has Haagerup's property (H).
    
    \item\label{Assumption:DichotomyHolds} $\G=\G_1\times \G_2$ is a product of weakly amenable, non-amenable, bi-exact, ICC groups.

        \item\label{Assumption:AmenableCentralisers} For any $h\in \G\setminus\L$ the subgroup $\L\cap h\L h^{-1}$ is amenable.

        \item\label{Assumption:CorelessInclusion} The subgroup $\L$ contains no non-trivial normal subgroup of $\G.$
    
     \item\label{Assumption:NoFiniteDimReps} $\G$ has no non-trivial finite dimensional representations.
    
    \item\label{Assumption:CocycleSuperrigidity} The action of $\G_1$ on $\faktor{\G}{\Lambda}$ has infinite orbits and the action of $\G_2$ on $\faktor{\G}{\L}$ admits no invariant mean. 

    \item\label{Assumption:Action} The subgroup $\{g\in \L : \beta_g=\id_{A_0}\}\leq \L$ is non-amenable.
    
    \item\label{Assumption:InnerAutOfGrp} Every automorphism of $\G$ which globally preserves $\L$ is inner.
\end{assumptionlist}

\begin{lemma}\label{Lemma:Out(Corner)}
    Suppose $(A_0,\p_0)$ is a III$_1$ factor with separable predual endowed with a faithful normal state, $\L\leq \G$ a pair of groups and $\L\overset{\b}\acts (A_0,\p_0)$ a state-preserving action. Denote by $(M,\p)=M(A_0,\p_0,\L\leq \G,\beta)$ the von Neumann algebra obtained via coinduction as in Definition \ref{DefCoinduction}. Suppose the original data satisfies either of \ref{Assumption:InjectiveBase} or \ref{Assumption:PropertyT}, as well as \ref{Assumption:DichotomyHolds}- \ref{Assumption:CorelessInclusion} above and let $\tilde{\theta}$ be a trace-preserving automorphism of the continuous core $c_\p(M).$   

    \begin{enumerate}[label=\alph*)]
        \item If $p\in L_\p(\R)$ is any finite-trace projection which is fixed by $\tilde{\theta}$ then up to unitary conjugation by an element of $pc_\p(M)p$ we have $\tilde{\theta}(pc_\p(A)p)=pc_\p(A)p.$
        \item Any trace-preserving automorphism of $c_\p(M)$ can be unitarily conjugated to an automorphism which globally preserves $c_\p(A).$
    \end{enumerate}
    
\end{lemma}

\begin{proof}
Throughout the proof we use the following notation: we denote the continuous cores $c_\p(A)$ and $c_\p(M)$ by $\A$ and $\M$ repsectively - recalling $\M=\A\rtimes \G -$ and for every subset $F$ of $I$ we denote by $\A_F$ the canonical copy of $c_\p(A_F)$ inside $\A=c_\p(A)$. Here, $A_F$ is the canonical copy of $(A_0,\p_0)^{F}$ inside $A,$ as introduced before Definition \ref{DefCoinduction}. Note from the onset that assumption \ref{Assumption:CorelessInclusion} allows us to invoke Proposition \ref{PropActionIsOuter} and conclude $\A$ is irreducible in $\M.$ 

\bigskip

$a)$ We claim first that in either case $\tilde{\theta}(p\A p)$ is amenable relative to $p\A p$ inside $p\M p.$ If \ref{Assumption:InjectiveBase} holds and $A_0$ is hyperfinite, then $A,\A$ and $p\A p$ all remain hyperfinite so the claim holds automatically. 
        
    Suppose instead we are working with assumption \ref{Assumption:PropertyT}. We will denote by $\FF(I)$ the net of finite subsets of $I$ ordered by inclusion. Set $Q_0= \tilde{\theta}(p\pi_{\Lambda}(P_0))$ and note this remains isomorphic to $P_0$ and therefore continues to enjoy property (T). Since $\G$ has Haagerup's property we find by virtue of \cite[Theorem 18.1]{AnanthamanPopa} that a corner of $Q_0$ embeds into $p\A p$ inside $p\M p=p\A p \rtimes \G.$ We claim that in fact $Q_0\prec_{p\M p}p\A_F p$ for some finite subset $F$ of $I.$ To see this is the case we adopt the strategy of \cite[Remark 3.8]{Vae08}: we find some $n\in \N_{>0},$ a projection $q\in M_n(\C)\otimes p\A p$ as well as a unital normal *-homomorphism $\psi:Q_0\to q(M_n(\C)\otimes p\A p)q$ and a non-zero partial isometry $v\in p(M_{1,n}(\C) \otimes \M)q$ such that $xv=v\psi(x)$ for all $x\in Q_0$ where we may furthermore assume $q$ is the support projection of $E_{M_n(p\A p)}(v^*v).$ It then suffices to prove $\psi(Q_0)\prec_{p\A p} p\A_F p$ for some $F\in \FF(I).$

        However, $\psi(Q_0)$ itself still has property (T) so that the embedding $\psi(Q_0)\hookrightarrow qM_n(p\A p)q$ is rigid. Consequently, by considering the increasing net of tracial c.p. maps $\left(qE_{M_n(p\A_Fp)}q\right)_{F\in \FF(I)},$ they converge pointwise in $\norm{\cdot}_2$ to the identity and therefore on the unit ball of $\psi(Q_0)$ they will converge uniformly in $\norm{\cdot}_2.$ As such, there is some finite subset $F$ of $I$ satisfying $\norm{qE_{M_n(p\A_F p)}(u)q}_2\geq \frac{1}{2}$ for all $u\in \U(\psi(Q_0))$ proving indeed $\psi(Q_0)\prec_{qM_n(p\A p )q}p\A_F p$ and therefore $Q_0\prec_{p\M p}p\A_F p.$ 

        In particular, inside $\M$ we have $Q_0\prec_\M \A_F$ with $F$ finite. Nevertheless we cannot have $Q_0\prec_\M \A_{\emptyset}=L_\p(\R)$ as the former is a diffuse factor while the latter is abelian. Therefore $F\neq \emptyset$ and by choosing $F$ to be minimal with the property $Q_0\prec_\M \A_F$ we can assume that for every $F'\subsetneq F$ we have $Q_0\nprec_\M \A_{F'}$ so that Lemma \ref{Filtrations and QuasiNormalisers} applies showing $\tilde{\theta}(p\A p)\prec_\M \A\rtimes \Stab(F).$ Remark \ref{IntertwiningRemarkFactors} then allows us to infer in fact $\tilde{\theta}(p\A p)\prec_{p\M p}p\A p\rtimes \Stab(F)$ and from now on we work in the II$_1$ factor $p\M p=p\A p \rtimes \G.$

             First we apply \cite[Theorem 6.16]{PopaVaesFirst} - note $p\A p \rtimes \text{Stab}(F)$ is a factor so the assumptions hold, proving $\tilde{\theta}(p\A p )\prec_{p\M p} p \A p \rtimes \text{Stab}(F')$ whenever $F'$ is a finite union of translates of $F.$ Assumption \ref{Assumption:AmenableCentralisers} allows us to find some finite $F'\subset I$ with $\text{Stab}(F')$ amenable such that $p\tilde{\theta}(\A)p\prec_{p\M p} p\A p \rtimes \Stab(F').$ In this case, note $\tilde{\theta}(\A)$ is irreducible in $\M,$ and therefore also $p\tilde{\theta}(\A)p$ is irreducible in $p\M p,$ ensuring the assumptions of \cite[Lemma 2.4 2)]{DIH} hold, and therefore $p\tilde{\theta}(\A)p\overset{f}\prec_{p\M p} p\A p\rtimes \Stab(F')$ which in turn means $p\tilde{\theta}(\A)p$ is amenable relative to $p\A p\rtimes \Stab(F')$ inside $p\M p$ by \cite[Lemma 2.6 3)]{DIH}. Nevertheless, $\Stab(F')$ being amenable means $p\A p\rtimes \Stab(F')$ is amenable relative to $p\A p,$ leading to the conclusion that $p\tilde{\theta}(\A)p$ is amenable relative to $p\A p$ in $p\M p.$

     We have found in particular that in either case $\tilde{\theta}(p\A p)$ is amenable relative to $p\A p\rtimes \G_1$ inside $(p\A p\rtimes \G_1)\rtimes \G_2.$ Assumption \ref{Assumption:DichotomyHolds} then allows us to appeal to \cite[Theorem 1.4]{PVDichotomy} which shows that either $\tilde{\theta}(p\A p)\prec_{p\M p}p\A p\rtimes \G_1$ or $p\M p$ is amenable relative to $p\A p\rtimes \G_1$ inside $p\M p$ - indeed, note since $p\in \A^\G$ we have that $p\A p$ stays regular in $p\M p$ and therefore also $\tilde{\theta}(p\A p)$ is regular in $p\M p.$  However, the second case is equivalent to amenability of $\G_2$ which is ruled out by our hypothesis. Of course, by symmetry we also find $\tilde{\theta}(p\A p)\prec_{p\M p}p\A p\rtimes \G_2$ and since $p\A p\rtimes \G_1,p\A p\rtimes \G_2$ form a non-degenerate commuting square with $p\A p$ inside $p\M p$, and are both regular, \cite[Lemma 2.8]{DIH} shows in fact $\tilde{\theta}(p\A p)\prec_{p\M p} p\A p$ holds. 

    To conclude, we apply first \cite[Proposition 3.1]{VaesIntertwining} to the crossed product $p\A p \rtimes \G$ and the subalgebra $\tilde{\theta}(p\A p)$ playing the role of $N.$ We thus find a unitary $u\in p\M p$ with $u\tilde{\theta}(p\A p)u^*\subseteq p\A p.$ On the other hand, we can view $p\M p$ as $\tilde{\theta}(p\A p) \rtimes \G$ and apply \cite[Proposition 3.1]{VaesIntertwining} to this realisation, with $p\A p$ playing the role of $B$ this time, which provides a unitary $v\in p\M p$ with $vp\A p v^*\subseteq \tilde{\theta}(p\A p).$ As such, we find $(uv)p\A p (uv)^*\subseteq u\tilde{\theta}(p \A p) u^*\subseteq p\A p.$ By considering the Fourier decomposition of $uv,$ outerness of the action $\G \acts p\A p$ then shows $uv=\w u_g$ for some $\w\in \U(p\A p)$ and some $g\in \G $ which proves in fact $(uv)p\A p (uv)^*=p\A p$ and therefore also forces $u\tilde{\theta}(p\A p) u^*=p\A p.$ 

\bigskip

$b)$ Fix any non-zero finite-trace projection $p_0\in L_\p(\R)$ and note $p_0$ and $\tilde{\theta}(p_0)$ are unitarily equivalent in $\M$ since $\tilde{\theta}$ is trace-preserving. Thus, up to an inner automorphism of $\M$ we may assume $\tilde{\theta}(p_0)=p_0$ so applying part $a)$ above we find a unitary $u\in \U(p_0\M p_0)$ such that $\Ad(u)\circ \tilde{\theta}(\cdot)$ globally preserves $p_0\A p_0.$

As $\A$ is a II$_\infty$ factor we can find a sequence of pairwise orthogonal projections $(p_n)_{n\geq 1}$ in $\A,$ all of them equivalent to $p_0,$ such that $\sum_{n\geq 0} p_n=1_\M.$ For every $n\geq 0$ let $v_n\in \A$ be a partial isometry satisfying $v_nv_n^*=p_n$ and $v_n^*v_n=p_0.$ Then, one defines the unitary $V=\sum_{n\geq 0}v_nu\tilde{\theta}(v_n^*)$ via SOT-convergence and checks that the automorphism $$\Ad(V)\circ\tilde{\theta}(x)=\sum_{m,n\geq 0}v_mu\tilde{\theta}(v_m^*xv_n)u^*v_n^*$$ globally preserves $\A=c_\p(A).$

\end{proof}

% Before proceeding to the next lemma, we need to record the following easy consequence of the Jankov--von Neumann uniformisation theorem. 

% \begin{proposition}\label{Uniformization}
%     Suppose $P$ is an abelian von Neumann algebra with separable predual and let $\ell^2$ be the usual separable infinite-dimensional Hilbert space. Then, any projection in $B(\ell^2)\tens P$ is unitarily equivalent to a projection in $D\tens P$ where $D\cong \ell^\infty$ is the subalgebra of bounded operators on $\ell^2$ which are diagonal with respect to the canonical basis.  
% \end{proposition}

% \begin{proof}
%     Write $P\cong L^\infty(X,\mu)$ for some standard probability space $(X,\mu)$ and fix a projection $q\in B(\ell^2)\tens P$ which we view as a Borel-measurable map $X\ni x\mapsto q_x\in B(\ell^2)$ such that $q_x$ is a projection for $\mu$-almost all $x\in X.$ Note if we endow the unitary group $\U(\ell^2)$ with its standard Borel structure coming from the weak operator topology then the set $\{(x,u)\in X\times \U(\ell^2): uq_xu^* \in D\}$ is Borel-measurable since the map $B(\ell^2)_1\times \U(\ell^2)\ni (a,u)\mapsto uau^*\in B(\ell^2)_1$ is continuous when we endow the unit ball $B(\ell^2)_1$ as well as $\U(\ell^2)$ with the strong operator topologies. Thus, the Jankov--von Neumann uniformization Theorem allows us to find a $\mu$-measurable field of unitaries $(u_x)_{x\in X}$ such that $\mu$-a.e. $u_xq_xu_x^*\in D.$ Consequently, the map $u:X\to u_x\in \U(\ell^2)$ defines a unitary in $L^\infty(X,B(\ell^2))\cong P\tens B(\ell^2)$ such that $uqu^*\in D\tens P.$ 
% \end{proof}

    \begin{lemma}\label{Lemma:ApplyingCocycleSuperrigidity}
    Let $(A_0,\p_0)$ be a III$_1$ factor endowed with a faithful normal state, $\L\leq \G$ a pair of groups and $\L\overset{\beta}\acts (A_0,\p_0)$ a state-preserving action. Construct the algebra $(M,\p)=M(A_0,\p_0,\L\leq \G,\beta)$ as in Definition \ref{DefCoinduction} and suppose assumptions \ref{Assumption:CorelessInclusion}-\ref{Assumption:CocycleSuperrigidity} are satisfied. Then, any trace-preserving automorphism of the continuous core $c_\p(M)$ which globally preserves $c_\p(A)$ can be unitarily conjugated to an automorphism which globally preserves both $c_\p(A)$ and $L(\G)$ and whose restriction to $L(\G)$ is induced from an automorphism of $\G.$ 
         
    \end{lemma}

\begin{proof}
Still using the notation $\A=c_\p(A)$ and $\M=c_\p(M)=\A\rtimes \G,$ let $\tilde{\theta}$ be any trace-preserving automorphism of $\M$ which globally preserves $\A.$ Firstly, we can choose a partition of unity $(p_n)_{n\geq 0}$ in $\A$ consisting of projections in $L_\p(\R)$ all of which have the same finite trace. Since $\A$ is a factor they are pairwise equivalent in $\A$ so we can find partial isometries $(v_n)_{n\geq 0}$ in $\A$ with $v_nv_n^*=p_n$ and $v_n^*v_n=p_0$ for all $n.$ Furthermore, since $\tilde{\theta}$ is trace-preserving, $p_0$ and $\tilde{\theta}(p_0)$ are unitarily equivalent in $\A$. If $\w\in U(\A)$ is such that $\w\tilde{\theta}(p_0)\w^*=p_0$ then, $W=\sum_{n\geq 0}v_n\w\tilde{\theta}(v_n^*)$ defines a unitary in $\M$ and by replacing $\tilde{\theta}$ with $\Ad(W)\circ \tilde{\theta}$ we may assume not only that $\tilde{\theta}$ preserves $\A$ globally, but in fact fixes each projection $p_n$ pointwise.   

Recalling the action $c_\p(\a)$ of $\G$ on $\A$ is outer by Proposition \ref{PropActionIsOuter} -- afforded to us by Assumption \ref{Assumption:CorelessInclusion} -- it follows that we can find some automorphism $\rho$ of $\G$ together with a $1$-cocycle $w:\G\to \U(\A)$ such that   $\tilde{\theta}(u_g)=w_{\rho(g)}u_{\rho(g)}$ for all $g\in \G.$ Furthermore, since every $u_g$ commutes with $L_\p(\R),$ the fact that $\tilde{\theta}(p_n)=p_n$ for all $n$ shows every $w_g$ also commutes with every $p_n$ so that for all $n$ the map $\G\ni g\mapsto p_nw_g\in \U(p_n\A p_n)$ remains a $1$-cocycle for the compression of $c_\p(\a)$ to $p_n\A p_n.$   

Thus, let $p$ be any of the $p_n$'s and note assumption \ref{Assumption:CocycleSuperrigidity} allows us to apply Theorem \ref{CocycleSuperrigidityUsefulVersion} to the $1$-cocycle $(pw_g)_{g\in \G},$ yielding a finite-trace projection $q\in B(\ell^2)\tens L_\p(\R)$ together with a partial isometry\footnote{see the comment before Theorem \ref{CocycleSuperrigidity} for the notation $(\ell^2)^*\tens p\A p$} $V\in (\ell^2)^*\tens p\A p$ and a group homomorphism $c:\G\to \U((pL_\p(\R) \tens B(\ell^2))q)$ satisfying $$VV^*=p, \text{ } V^*V=q, \text{ and } pw_g\a_g(V)=Vc_g \text{ for every } g\in \G.$$ 

Firstly, we show $c$ is trivial. Indeed, under the isomorphism $L_\p(\R)\cong L^\infty(\R)$ provided by the Fourier transform, we may view $pL_\p(\R)\tens B(\ell^2)$ as equivalence classes of measurable maps $X\to B(\ell^2)$ where $X$ is a  standard non-atomic measure space equipped with some finite measure $\mu$. Under this identification, $q$ becomes a measurable map $X\ni x\mapsto q_x\in B(\ell^2)$ such that $q_x$ is a projection of finite trace $\mu$-a.e and the homomorphism $c$ becomes a measurable map $X\times \G\ni (x,g)\mapsto c_x(g)\in \B(\ell^2)$ such that for every $g\in \G,$ a.e. in $x,$ the element $c_x(g)$ is a partial isometry with both left- and right- support equal to $q_x$ and for every pair $(g,h)\in \G\times \G$ the relation $c_x(gh)=c_x(g)c_x(h)$ holds on a co-null set denoted $X_{(g,h)}.$ Since $\G$ is countable, the intersection $Y=\cap_{(g,h)\in \G\times \G}X_{(g,h)}$ remains co-null and for every $y\in Y$ the map $\G\ni g\mapsto c_y(g)\in \U(q_y\ell^2)$ is a finite dimensional representation of $\G$ and is therefore trivial by assumption \ref{Assumption:NoFiniteDimReps}.  This is therefore showing $c_y(g)=q_y$ for every $y\in Y$ and every $g\in \G$ which is precisely to say $c_g=q$ for every $g\in \G$ when viewing $c$ as a cocycle with values in $(pL_\p(\R)\tens B(\ell^2))q.$ 

Consequently, we find $pw_g\a_g(V)=V$ for every $g\in \G$ and we will argue that we may assume $q=e_{11}\tens q_0$ where $q_0\in pL_\p(\R)$ is a projection and $e_{11}\in B(\ell^2)$ the projection onto the first coordinate. Indeed, note the map $p\M p \ni x\mapsto V^*\tilde{\theta}(x)V\in q(B(\ell^2)\tens p\M p)q$ is an isomorphism mapping every $pu_g\in p\M p$ to $qu_{\rho(g)}.$ In particular, it maps $pL(\G)$ to $q(\C\otimes pL(\G)p)q$ and passing to relative commutants shows it therefore must map $pL_\p(\R)$ to $q(B(\ell^2)\otimes pL_\p(\R))q.$ As such, $q$ must be an abelian projection and viewing it as a measurable map $X\ni x \mapsto q_x\in B(\ell^2)$ as above, this means $\mu$-a.e. $q_x$ has rank $0$ or $1.$ Defining $X_1\subset X$ as the set of those $x\in X$ with $\text{rk}(q_x)=1,$ the set $X_1$ is measurable and the original projection $q$ has the same central weight in $B(\ell^2)\otimes pL_\p(\R)$ as $e_{11}\tens \mathbf{1}_{X_1},$ since the central weight on this algebra is given by $Tr\otimes \id.$ Noting also $p$ and $q$ have the same scalar-valued trace, up to conjugation by a unitary in $B(\ell^2)\otimes pL_\p(\R)$ -- on which the $\G$-action is trivial -- we may assume $q=e_{11}\otimes p$ and $V=(\overline{V},0, 0, ...)$ with $\overline{V}$ a unitary in $p\A p$ that satisfies $w_gu_g\overline{V}=\overline{V}u_g.$       

Recalling $p$ was one of the projections $p_n$ from above, it follows that for every $n\geq 0$ we can find some unitary $U_n\in \U(p_n\A p_n)$ such that $\Ad(U_n^*)\circ \tilde{\theta}$ is an automorphism of $p_n\M p_n$ which globally preserves $p_n\A p_n$ and furthermore sends $p_nu_g$ to $p_nu_{\rho(g)}$ for every $g\in \G.$ Consequently $\overline{U}=\sum_n{U_n}$ is a unitary in $\M$ with $\overline{U}^*\tilde{\theta}(\A)\overline{U}=\A$ and also $\overline{U}^*\tilde{\theta}(u_g)\overline{U}=u_{\rho(g)}$ for all $g\in \G,$ thus proving our claim. 
\end{proof}

As a consequence we can then prove:

\begin{theorem}\label{AutomorphismComputation}
    Suppose $(A_0,\p_0),\L\leq \G,$ and $\b$ are as in Definition \ref{DefCoinduction} and satisfy either \ref{Assumption:InjectiveBase} or \ref{Assumption:PropertyT}, together with \ref{Assumption:DichotomyHolds}-\ref{Assumption:InnerAutOfGrp}. Then $M$ is a full factor and the map $\Phi:\Aut(A_0,\p_0)^\beta\to \Out(M)$ is a topological isomorphism.  
\end{theorem}

\begin{proof}
    Let $\theta$ be any automorphism of $M.$ According to \cite[Section 12]{Haagerup1990} this extends to an automorphism $\tilde{\theta}=c_\p(\theta)$ of the continuous core, which is trace-preserving and commutes with the dual action $(\y_t)_{t\in\R}$ of $\R$ on the core. According to Lemma \ref{Lemma:Out(Corner)} and Lemma \ref{Lemma:ApplyingCocycleSuperrigidity} we can find a unitary $U\in c_\p(M)$ such that $\Ad(U)\circ \tilde{\theta}$ globally preserves $c_\p(A)$ and on $L(\G)$ it is of the form $u_g\mapsto u_{\rho(g)}$ for some automorphism $\rho$ of $\G.$ In particular, we have the following computation: $$\y_t(U)U^*c_\p(A) U\y_t(U^*)=\y_t(U)\tilde{\theta}(c_\p(A))\y_t(U^*)=\y_t\left(U\tilde{\theta}(c_\p(A))U^*\right)=c_\p(A) \text{ for all } t\in \R.$$ 
This shows $U\y_t(U^*)\in \NN_{c_\p(M)}(c_\p(A)).$ However, since $c_\p(A)$ is a factor and the action of $\G$ on this factor is outer, by considering the Fourier decomposition it follows that the normaliser $\NN_{c_\p(M)}(c_\p(A))$ is given by the canonical copy of $\U(c_\p(\A))\rtimes \G$ inside $\U(\M).$ Since $\G$ is discrete, SOT continuiuty of the map $\R\ni t\mapsto U\y_t(U^*)$ shows there is some $g\in \G$ such that $U\y_t(U^*)\in \U(c_\p(A))u_g$ for all $t\in \R$ and evaluating at $t=0$ shows in fact $g=e.$ Furthermore, since $(\y_t)_t$ fixes $L(\G)$ pointwise and $\Ad(U)\circ \tilde{\theta}$ globally preserves this subalgebra, we may consider the following computation: $$U\y_t(U^*)U\tilde{\theta}(x)U^*\y_t(U)U^*=U\y_t(U^*)\y_t\left(U\tilde{\theta}(x)U^* \right)\y_t(U)U^*=U\tilde{\theta}(x)U^* \text{ for every } x\in L(\G) \text{ and } t\in \R.$$
    Hence, the unitary $U\y_t(U^*)$ lives in $L(\G)'\cap c_\p(M)=L_\p(\R)$ for all $t\in \R.$ Moreover, $\R\ni t\mapsto U\y_t(U^*)\in L_\p(\R)$ is by construction a $1$-cocycle for the dual action of $\R$ on $L_\p(\R)$ and (the proof of) \cite[Ch. XII, Theorem 1.11]{TakesakiII} shows these are all coboundaries. As such, we find some unitary $v\in L_\p(\R)$ such that $v^*U=\y_t(v^*U)$ for all $t\in \R,$ proving $V=v^*U\in c_\p(M)^\y=M.$

    Since $L_\p(\R)$ commutes with $L(\G)$ and the restriction of $\tilde{\theta}$ to $M$ is $\theta$ itself, it follows that $\Ad(V)\circ \theta$ still sends $u_g$ to $u_{\rho(g)}$ for every $g\in \G$ and furthermore $V\theta(A)V^*\subseteq M\cap c_\p(A)=A$ since $v$ normalises $c_\p(A).$ Also note since $L(\G)$ is irreducible in $M,$ and by construction lives in the centraliser of the state $\p,$ we have that for every $x\in M$ the value $\p(x)$ can be recovered from the identity $$\{\p(x)1_M\}=\{uxu^*:u\in \U(L(\G)) \}\cap \C1_M,$$ which follows from a standard averaging argument. Since $\Ad(V)\circ \theta$ globally preserves $L(\G),$ it follows that this automorphism is automatically $\p$-preserving. 

    Finally, we argue the class of $\theta$ in $\Out(M)$ lands in the image of $\Phi.$ Since we are only interested in $\theta$ up to inner conjugacy, we may effectively replace $\theta$ with $\Ad(V)\circ \theta$ and assume $\theta$ is state-preserving, satisfies $\theta(A)=A$ and $\theta(u_g)=u_{\rho(g)}$ for every $g\in \G.$ Thus, if $\L_0=\{g\in \L:\beta_g=\id_{A_0}\}$ then $\L_0$ is non-amenable by assumption \ref{Assumption:Action} and for every $g\in \L_0$ the element $u_g$ commutes with $\pi_\L(A_0)\subseteq A.$ In particular, $u_{\rho(g)}$ commutes with $\theta(\pi_\L(A_0)),$ or equivalently $\a_{\rho(g)}$ pointwise fixes the subalgebra $\theta(\pi_\L(A_0)).$
    
    Nevertheless, at the level of the GNS construction, $L^2(A,\p)$ we have an orthogonal decomposition $L^2(A,\p)=\bigoplus_{F}\H_F$ indexed by the finite subsets $F$ of $I=\faktor{\G}{\L}$ given by $\H_F=\otimes_{i\in I}\H_F^{(i)}$ with $\H_F^{(i)}=L^2(A_0,\p_0)\ominus \C$ if $i\in F$ and $H_F^{(i)}=\C$ otherwise. This decomposition satisfies $\a_g(\H_F)=\H_{gF}$ and consequently we see the subgroup $\rho(\L_0)$ can only have a common non-trivial fixed point in $A$ if there exists a finite family $\{F_1,F_2,...,F_n\}$ of finite subsets of $I$ which is globally preserved by $\rho(\L_0),$ and the fixed points are all supported on $\bigoplus_{i=1,n}.$ In this case, however, $F=F_1\cup F_2\cup...\cup F_n$ is a finite subset of $I$ which is globally preserved by $\rho(\L_0)$ and all the fixed points $x\in A^{\rho(\L_0)}$ live in the canonical copy of $A_0^{\tens F}$ inside $A.$ Conseuqnelty, since $\rho(\L_0)$ normalises $F,$ the stabiliser $\Stab(F)\cap\rho(\L_0)$ of $F$ in $\rho(\L_0)$ is a finite index subgroup of $\rho(\L_0)$ and is in particular non-amenable. However, if $|F|\geq 2$ then $\Stab(F)$ is amenable by assumption \ref{Assumption:AmenableCentralisers} so it must be the case that the original family $(F_i)_{i=1,n}$ only contained one non-empty subset, which is a singleton of the form ${h\L}.$ This implies  $\rho(\L_0)\leq h\L h^{-1}$ and $\theta(\pi_\L(A_0))\subseteq \pi_{h\L}(A_0).$ 
    
    Consequently, if we now replace $\theta$ by $\Ad(u_h^*)\circ \theta$ and $\rho$ by $\Ad(h^{-1})\circ \rho$ we find that in addition to $\p\circ \theta=\p,\theta(A)=A$ and $\theta(u_g)=u_{\rho(g)}$ we may furthermore assume $\theta(\pi_{\L}(A_0))\subseteq A_0.$ Note however the relation $\theta(\pi_{g\L}(A_0))=\theta\left(\Ad(u_g)(\pi_\L(A_0))\right)=\Ad(u_{\rho(g)})(\pi_\L(A_0))$ shows that if $\theta(\pi_\L(A_0))$ is a proper subalgebra of $\pi_{\L}(A_0)$ then for every $g\in \G$ also $\theta(\pi_{g\L}(A_0))$ is a proper subalgebra of $\pi_{\rho(g)\L}(A_0)$ and consequently $\theta(A)$ is a proper subalgebra of $A.$ Since we have in fact equality $\theta(A)=A$ it must be the case that also $\theta(\pi_\L(A_0))=\pi_\L(A_0).$ Considering normalisers, we find also the following holds: $$\theta\left(\NN_{M}(\pi_\L(A_0))''\cap L(\G)) \right)=\NN_M(\pi_\L(A_0))'' \cap L(\G).$$ By considering Fourier decompositions, we see that a unitary $u$ in $L(\G)$ can only normalise $\pi_\L(A_0)$ if in fact $u\in L(\L)$ so the above leads to $\theta(L(\L))=L(\L)$ which then implies $\rho(\L)=\L$ so by assumption \ref{Assumption:InnerAutOfGrp}, $\rho$ is an inner automorphism of $\G,$ which in light of assumptions \ref{Assumption:AmenableCentralisers} and \ref{Assumption:Action} must be implemented by an element of $\L.$ Consequently, after further composing with an inner automorphism of $M,$ we find that $\theta(u_g)=u_g$ for all $g\in \G$ as well as $\theta(\pi_\L(A_0))=\pi_\L(A_0),$ and $\theta$ remains state-preserving, which is precisely to say $\theta=\Psi(\theta_0)$ where $\theta_0=\theta\circ \pi_\L$ and $\Psi$ is the map defined in Remark \ref{Remark:AutToOut}.

    Consequently, the map $\Phi:\Aut(A_0,\p_0)^\b\to \Out(M)$ is a continuous surjective group homomorphism. It is also injective as by construction any element in the image of $\Psi$ fixes $L(\G)$ pointwise, whereas an inner automorphism of $M$ which fixes $L(\G)$ pointwise must be trivial on all of $M$ since $L(\G)'\cap M=\C1_M$ and $\G$ has no non-trivial characters. Consequently, $\Phi$ is injective and we claim this readily implies $M$ is full. Indeed, if $G=\Aut(A_0,\p_0)^\b$ then $G$ is a Polish group which acts continuously on the Polish group $\Inn(M)\cong \faktor{\U(M)}{\mathbb{T}}$ (endowed with the quotient of the weak operator topology on $\U(M)$) thus defining a semidirect product $\Inn(M)\rtimes G$ which is itself Polish. The map $\Phi=q\circ \Psi$ being a bijection is precisely saying the continuous group homomorphism $$\Inn(M)\rtimes G\ni (\Ad(u),g)\mapsto \Ad(u)\circ \Psi(g)\in \Aut(M)$$ is itself bijective. It follows this last map is in fact a topological isomorphism, and since $\Inn(M)$ is closed in $\Inn(M)\rtimes G$ by construction, it follows that $\Inn(M)$ is closed in $\Aut(M)$ and $M$ is full. Furthermore this means $\Out(M)$ is a Polish group and therefore $\Phi$ is a topological isomorphism.

\end{proof}

%% file: GroupConstruction.tex
This section is dedicated to the construction of a pair of groups $\L\leq \G$ which satisfy the assumptions in the previous section. Since our goal is merely to prove existence of a pair of groups $\L\leq \G$ which satisfy assumptions \ref{Assumption:DichotomyHolds}-\ref{Assumption:InnerAutOfGrp} , we do not attempt a very general construction -- rather the argument will be somewhat ad hoc. 

We borrow a number of ideas from \cite{Mommaerts}, which carries out a computation of the outer automorphism group of a II$_1$ factor obtained via coinduction. We use the same group $\G=(A_\infty*A_\infty)\times (A_\infty*A_\infty)$ as in \cite[Section 4]{Mommaerts} and a similar construction of $\L:$ we employ \cite[Lemma 4.3.1]{Mommaerts} recalled below which shows for two sequences of distinct elements $(a_n)_n$ and $(b_n)_n$ in $A_\infty \setminus\{e\},$ viewed in different free factors, the elements $(a_nb_n)$ are free from one-another in $A_\infty*A_\infty.$  Then, Mommaerts constructs $\L$ as the subgroup generated by $(a_{n+1}b_{n+1},a_nb_n)$ in $\G$ using appropriate central  sequences $(a_n)_n, (b_n)_n.$ Our construction of $(a_n)_n$ and $(b_n)_n$ is itself very much inspired from \cite[Theorem 4.3.18]{Mommaerts} although we make a different explicit choice and we take $\L$ to be generated by $(a_nb_n,\mu(a_nb_n))_n$ in $\G,$ where $\mu:A_\infty*A_\infty\to A_\infty*A_\infty$ is a non-isomorphic embedding. 

The goal that our modification achieves is it shows the subgroup $\L_0=\<a_nb_n:n\in \N_{>0}\>\leq A_\infty*A_\infty$ is malnormal, i.e. for every $h\in A_\infty*A_\infty\setminus \L_0$ one has $\L_0\cap h\L_0h^{-1}=\{e\}.$ In turn, malnormality of $\L_0$ ensures assumption \ref{Assumption:AmenableCentralisers} holds. This is relevant as it is used in the proof of Lemma \ref{Lemma:Out(Corner)} together with assumption \ref{Assumption:PropertyT}, whereas the computation in \cite{Mommaerts} deals with the case when the base algebra is abelian.

We also keep the same notation as in \cite{Mommaerts}. Recall first that a non-trivial element of a free product $\G_1*\G_2$ can be uniquely written as an alternating product of non-trivial elements from $\G_1$ and $\G_2,$ called the reduced form of $x.$ We denote for an element $x\in \G_1*\G_2$ by $F(x)$ and $L(x)$ the first and last letter appearing in this expression, and by $|x|$ the word-length of $x$ -- the number of factors in the reduced form. We begin by recalling the following: 

\begin{lemma}(\cite[Lemma 4.3.1]{Mommaerts})\label{Kiefer}
    Let $(a_n)_{n\in \N}\in \G_1\setminus\{e\}$ and $(b_n)_{n\in \N}\in \G_2\setminus\{e\}$ be two sequences of distinct elements. Then the elements $(a_nb_n)_n\in \G=\G_1*\G_2$ freely generate a copy of $\F_{\infty}$ in $\G_1*\G_2$ and every $g\in \<a_nb_n:n\in \N \>\setminus \{e\}$ satisfies $|g|\geq 2, F(g)\in \{a_n,b_n^{-1}:n\in \N\}$ and $L(g)\in \{ a_n^{-1},b_n:n\in \N\}.$ 
\end{lemma}

Building on the above, we prove the following:

\begin{lemma}\label{StructureOfSubwords}
    Suppose $\G_1,\G_2$ are groups and $\G=\G_1*\G_2$ their free product. Let $(a_n)_n$ and $(b_n)_n$ be sequences of distinct elements in $\G_1\setminus\{e\},\G_2\setminus\{e\}$ respectively, and define $\L\leq \G$ as the subgroup generated by $(a_nb_n)_n.$ Assume $x,y\in \G\setminus \L$ are reduced words such that $L(x)$ and  $F(y)$ live in different free factors of $\G$ and $xy\in \L.$ Then, there are $\l,\mu\in \L$ as well as $x_1\in \{a_n,b_n^{-1}:n\in \N \}$ and $y_1\in \{ a_n^{-1},b_n: n\in \N \}$ satisfying $x=\l x_1$ and $y=y_1\mu.$   
\end{lemma}

\begin{proof}
    Note the statement about $y$ follows from the one about $x$ by considering $y^{-1}x^{-1}\in \L.$ Thus, we only prove the first claim. We proceed by induction on $|x|.$ 
    If $|x|=1$ then $x=F(xy)$ and the claim follows from Lemma \ref{Kiefer} recalled above. 
    
    Assume now $|x|\geq 2$ and the claim holds for all elements of strictly smaller length. Since the word $xy$ is already in reduced form, we see $F(x)=F(xy)\in \{ a_n,b_n^{-1}\},$ again by Lemma \ref{Kiefer}. If $F(x)=a_n$ for some $n$ then $xy=a_nb_n(b_n^{-1}a_n^{-1}xy)\in \L$ showing $(b_n^{-1}a_n^{-1}x)y\in \L.$ Since $b_n^{-1}a_n^{-1}x$ has strictly smaller length compared to $x,$ the conclusion follows by induction. If $F(x)=b_n^{-1}$ for some $n$ then we consider $(a_nb_nx)y\in \L$ and a similar reasoning applies. 
\end{proof}

The one extra ingredient we need apart from the methods of \cite{Mommaerts} is a way of constructing malnormal subgroups in free products. We begin with the following definition, although we warn the reader that the terminology is specific to this paper and is not standard. 

\begin{definition}\label{Def:AdmissibleSet}
    We say a subset $A$ of a group $\G\setminus\{e\}$ is admissible if whenever $a,b,c,d$ are elements of $A\cup\{e\}$ the equality $ab^{-1}=cd^{-1}$ implies either $a=b$ and $c=d$ or $a=c$ and $b=d.$
\end{definition}

Note in particular, the above implies that whenever $a,b\in A\setminus\{e\}$ neither of $a^{-1},ab$ is in $A$ - that is to say $A$ is free of inverses and free of products. 

\begin{proposition}\label{MalnormalSubgroups}
    Suppose $\G_1,\G_2$ are groups and $(a_n)_{n\geq 1}, (b_n)_{n\geq 1}$ two sequences of distinct elements in $\G_1\setminus\{e\}$ and $\G_2\setminus\{e\}$ respectively such that the sets $A=\{a_n:n\in \N \}$ and $B=\{b_n:n\in \N \}$ are both admissible. Then, the subgroup $\L\leq \G=\G_1*\G_2$ generated by the elements $(a_nb_n)_{n\in \N}$ is malnormal in $\G.$
    
\end{proposition}

\begin{proof}
    Consider pairs of elements $(g,x)\in \left(\G\setminus \L\right)\times \left(\L\setminus \{e\}\right).$ We aim to show there is no such pair which also satisfies $gxg^{-1}\in \L.$ If there is such a pair, choose one with $|g|+|x|$ minimal. 
    
    Throughout we will use the observation that for any $n\in \N$ and any $x\in \G$ we have $a_nxa_n^{-1}\in \L$ if and only if $b_n^{-1}xb_n\in \L.$  
    
    We proceed now with some case-by-case analysis. Firstly, we distinguish between $|x|$ being even or odd. 
\begin{itemize}
    \item If $|x|$ is even then by \cite[Lemma 4.3.2]{Mommaerts} automatically $g\in \L$ or $g\in \L a_n$ for some $n$ so that the minimality condition ensures we have either $g=a_n$ or $g=b_n^{-1}$ for some $n,$ since $g\notin \L$ by assumption. Our first observation above allows us to only consider the case $g=a_n$. If $F(x) \in \G_1,$ the fact that $A$ is free of inverses and $|x|\geq 2$ show $a_nF(x)\neq e$ and consequently $F(a_nx)=a_nF(x).$ Since moreover $A$ is also free of products it follows $a_nF(x)\in\G_1\setminus A$ which is a contradiction. If $F(x)\in \G_2,$ by virtue of $|x|$ being even we find that $L(x)\in \G_1$ and we reach a contradiction by applying the same reasoning to $a_nx^{-1}a_n^{-1}.$ 
\item 
    Assume now $|x|$ is odd. In particular, $F(x)$ and $L(x)$ lie in the same free factor of $\G$ and also by Lemma \ref{Kiefer} we find $|x|\geq 3.$ We distinguish two further cases: 

    If $L(g)$ and $F(x)$ live in different factors of the free product then we may apply Lemma \ref{StructureOfSubwords} to $g$ and $xg^{-1}$ -- note $L(x)$ and $F(g^{-1})=L(g)^{-1}$ belong to different free factor of $\G$ so in particular $F(xg^{-1})=F(x)$ -- showing $g\in \L a_n=\L b_n^{-1}$ so by minimality together with our original observation we may assume $g=a_n$ for some $n$ but we still note that also $b_n^{-1}xb_n\in \L.$ Having $g=a_n$ forces $F(x)\in \G_2$ and therefore $F(x)\in B^{-1}.$ However, $B$ being free of inverses, together with $|x|\geq 2,$ shows $b_n^{-1}F(x)\neq e$ and also $L(x)b_n\neq e$ whence the first letter of $b_n^{-1}xb_n$ lives in $(BB)^{-1}$ which contradicts $b_n^{-1}xb_n\in \L$ as $B$ is free of products.

    If, on the other hand, $L(g)$ and $F(x)$ lie in the same free factor of $\G$ we proceed as follows. Either $L(g)F(x)=e$ or $L(g)F(x)\neq e.$ 
    
    In the first situation, we find that either $L(g)=a_n^{-1}$ or $L(g)=b_n$ for some $n.$ Say first $L(g)=a_n^{-1}$ and note this forces $F(x)=a_n$ which given the case we are in means $L(x)\in \G_1$ so that $F(a_n^{-1}xa_n)\in \G_2$ and $|a_n^{-1}xa_n|<|x|.$ This further implies then $|b_n^{-1}a_n^{-1}xa_nb_n|\leq |x|,$ and unless $g=a_n^{-1}$ the fact that $L(g)=a_n^{-1}$ means $|ga_nb_n|<|g|$ so the pair $(ga_nb_n,b_n^{-1}a_n^{-1}xa_nb_n)$ then contradicts minimality of $(g,x)$. If it happens that $g=a_n^{-1}$ then $a_n^{-1}xa_n\in \L\setminus \{e\}$ in which case $(a_n,a_n^{-1}xa_n)$ contradicts minimality of $(g,x)$ Similarly, if $L(g)=b_n$ then either $(gb_n^{-1}a_n^{-1},a_nb_nxb_n^{-1}a_n^{-1})$ will contradict minimality of $(g,x)$ or $g=b_n$ and $(b_n^{-1},b_nxb_n^{-1})$ contradicts minimality. 

    Finally, if $L(g)F(x)\neq e$ then we apply the same reasoning as above to $gx^{-1}g^{-1}$ to conclude that also $L(x)L(g)^{-1}\neq e.$ Therefore, we find $g_1\in \G$ a reduced (potentially trivial) word with $L(g_1)$ living in a different factor from $L(g)$ and a reduced (potentially trivial) word $x_1$ with both $F(x_1)$ and $L(x_1)$ living in different factors from $L(x)$ such that $g=g_1L(g)$ and $x=F(x)x_1L(x).$ In this case, consider the equality $gxg^{-1}=g_1\left(L(g)F(x)\right)x_1\left(L(x)L(g)^{-1}\right)g_1^{-1}.$ Applying  Lemma \ref{StructureOfSubwords} we find either $g_1\in \L$ or $g_1\in \L a_n.$ 
    
    If $g_1\in \L$ occurs, minimality forces $g_1$ to be trivial so that we find $|g|=1$ and $gxg^{-1}\in \L$ shows either $gF(x),gL(x)^{-1}\in A$ or $gF(x),gL(x)^{-1}\in B^{-1}.$ In either case, the equality $L(x)F(x)=(L(x)g^{-1})gF(x)$ and the fact that $A$ and $B$ are both admissible forces either $L(x)=L(x)g^{-1},$ which contradicts $g\notin \L,$ or $L(x)=F(x)^{-1}.$ In this case, since $|x|\geq 2$ we find that the pair $(F(x),L(x)xF(x))$ contradicts minimality of $(g,x).$ 

    Lastly, if $g_1\in \L a_n$ then by minimality either $g_1=a_n$ or $g_1=b_n^{-1}.$ By our observation that $a_nxa_n^{-1}\in \L$ if and only if $b_n^{-1}xb_n\in \L$ it suffices to consider the case $g_1=a_n.$ The above relation then implies $$(b_n^{-1}L(g)F(x))x_1(L(x)L(g)^{-1}b_n)=(b_n^{-1}L(g))x(b_n^{-1}L(g))^{-1}\in \L$$ so that $(b_n^{-1}L(g),x)$ contradicts minimality of $(g,x)$ thus concluding the proof.
    \end{itemize}
\end{proof}

We are now ready to present our construction. As explained in the beginning of the section, both Construction \ref{GroupConstruction} and Proposition \ref{AssumptionsHold} make use of the ideas of \cite[Theorem 4.3.18]{Mommaerts}. 

\begin{construction}\label{GroupConstruction}
    Consider $A_\infty$ the group of all finite even permutations of the positive integers and define $\G_0=A_\infty* A_\infty$ together with $\G=\G_0\times \G_0.$ Consider the monomorphism $\mu_0:A_\infty\to A_\infty$ given by $\mu_0(\sigma)(n)=\begin{cases}
        &1, \text{ if } n=1\\
        &\sigma(n-1)+1, \text{ for }n>1
    \end{cases}$
    and the monomorphism $\mu:\G_0\to \G_0$ given by $\mu=\mu_0*\mu_0.$ Finally, consider the elements $$a_n=(n, \text{ } n+1, \text{ }n+2)(n+3, \text{  } n+4, \text{ }...\text{ }5^n+n+2)\text{ and } b_n=(n, \text{ } n+1, \text{  }n+2)(n+3, \text{ } n+4, \text{  }... \text{ } 7^n+n+2)$$
\end{construction}
Consider the subgroup $\L_0$ of $\G_0$ generated by $(a_nb_n)_n$ - viewing $a_n$ in the first copy of $A_\infty$ and $b_n$ in the second copy - and the subgroup $\L=\{(x,\mu(x)):x\in \L_0 \}$ of $\G.$

\begin{proposition}\label{AssumptionsHold}
    The pair of groups $\L \leq \G$ from Construction \ref{GroupConstruction} satisfy assumptions \ref{Assumption:DichotomyHolds}-\ref{Assumption:CocycleSuperrigidity} together with \ref{Assumption:InnerAutOfGrp} from Section \ref{Section:OuterAutomorphismsComputation}.
\end{proposition}

\begin{proof}
    Note condition \ref{Assumption:DichotomyHolds} is ensured by the fact that $\G_0$ is a free product of amenable icc groups. Similarly, condition \ref{Assumption:NoFiniteDimReps} is satisfied since $A_\infty$ itself has no non-trivial finite-dimensional representations. To check assumption \ref{Assumption:CocycleSuperrigidity} note by construction $\G_0\times \{e\}\cap \L=\{(e,e)\}=\{e\}\times \G_2\cap \L$ which shows both actions of $\G_0$ on $I=\faktor{\G}{\L}$ are free and in particular have infinite orbits. Furthermore, this means at the level of $\{e\}\times\G_0$-sets, $I$ decomposes as a disjoint union $\bigsqcup_{n\in \N}\{n\}\times \G_0.$ Hence, if the action of $\{e\}\times \G_0$ on $I$ had an invariant mean, pulling it back through the $\G_0$-equivariant map on subsets $\G_0\supset    A\mapsto \bigsqcup_n\{n\}\times A$ yields an invariant mean on $\G_0$ which of course cannot happen as $\G_0$ is non-amenable.
    
    For the remaining two assumptions we need a better understanding of the sequences $(a_n)_n$ and $(b_n)_n.$ Note firstly they are both central in the sense of \cite[Definition 4.3.3]{Mommaerts} and they both generate $A_\infty$ since the $3$-cycles do. We also note the orders of all elements in the two sequences are pairwise distinct and all of them are odd numbers. In particular $A\cap A^{-1}=B\cap B^{-1}=\emptyset.$ We will show both sets are admissible in the sense of Definition \ref{Def:AdmissibleSet}. We prove this for $A$ and the same reasoning applies mutatis mutandis to $B.$

    Suppose first $a_ma_n=a_p$ for some $m,n,p\geq 1.$ Let $M=\max\{m,n,p\}$ and suppose $M$ occurs only once among $m,n,p.$ If this is the case, we consider the relation $a_ma_n=a_p$ together with its equivalent formulations $a_m=a_pa_n^{-1}$ and $a_n=a_m^{-1}a_p.$ In one of these three, the left-hand side moves $M+5^M+2$ to $M+3,$ while the right-hand side fixes $M +5^M+2$ - a contradiction.  Hence, $M$ must appear at least twice amongst $m,n,p$ but since neither of $a_m,a_n$ is the identity element, the only way this happens is if $a_m^2=a_p.$ Nevertheless considering the orders of these elements we find $m=p$ and we circle back to the contradiction $a_m=e.$ 

    Consider now $m,n,p,q\geq 1$ and suppose $a_ma_n^{-1}=a_pa_q^{-1}.$ Exactly as above, if $M=\max\{m,n,p,q\}$ appears only once amongst $m,n,p,q$ then in the equality $a_ma_n^{-1}=a_pa_q^{-1}$ exactly one of the left- and right- hand sides fixes the element $5^M+M+2,$ which cannot be the case. Thus, $M$ appears at least twice and if $m=M=n$ or $m=M=p$ we are done. Otherwise, by symmetry we may assume $m=M=q$ leading to $a_ma_n^{-1}=a_pa_m^{-1}$ and we may also assume  $n,p<m.$ However, if $p\neq n$ then by considering $r=\min\{n,p\}$ we find that in the above equality exactly one of the members fixes the element $r,$ which should not be the case. We are thus led to $n=p$ and consequently to $(a_ma_n^{-1})^2=e.$ 
    
    To check the above cannot happen let $\sigma=a_m^{-1}a_n.$ We prove $\sigma$ cannot have order 2 - so assume it does. Indeed, let $N=5^n+n+2$ and consider $\sigma(N)=a_m^{-1}(n+3).$ In light of $n<m,$ evaluating $a_m^{-1}$ at $n+3$ yields either $n+3$ if $m>n+3,$ or $m+2$ if it happens that $m=n+3,$ and otherwise it returns $n+2.$ Now, if $\sigma(N)=n+3$ then also $\sigma(n+3)=N$ which leads to $a_m^{-1}(n+4)=N,$ or equivalently $a_m(N)=n+4.$ However, since $N<5^m+m+2$ we find $a_m(N)\geq N-2>n+4$ so this case cannot occur. If we are in the exceptional case $m=n+3$ and $\sigma(N)=m+2$ then $\sigma(m+2)=N$ yields $a_m^{-1}(n+6)=N$ or $a_m(N)=n+6$ which again cannot happen as $m=n+3$ implies $m+3<N<5^m+m+2$ so that $a_m(N)=N+1.$ Finally, if $\sigma(N)=n+2$ then $\sigma(n+2)=N$ implies $n=a_m^{-1}(n)=N$ - a contradiction. Thus, $\sigma$ cannot have order $2$ and admissibility follows.

    In particular, by Proposition \ref{MalnormalSubgroups} $\L_0$ is malnormal in $\G_0.$ This allows us to prove assumption \ref{Assumption:AmenableCentralisers} holds. Suppose $(g,h)\in \G\setminus \L.$  Then at least one of the following happens: $g\notin \L_0$ or $h\neq \mu(g).$ Now if $g\notin \L_0$ then $\L\cap (g,h)\L(g^{-1},h^{-1})$ is trivial by malnormality of $\L_0.$ At the same time, if $h\neq \mu(g)$ then having $(x,y)\in \L \cap (g,h)\L (g^{-1},h^{-1})$ means $y=\mu(x)$ and $\mu(g^{-1}xg)=h^{-1}\mu(x)h$ proving $\mu(x)$ commutes with $h\mu(g^{-1}).$ Since the centraliser of a non-trivial element in a free product of groups is either cyclic or can be conjugated into one of the factors, the conclusion follows by noting the projection map $\L\ni (x,\mu(x))\mapsto \mu(x)\in \mu(\L_0)$ is an isomorphism. Malnormality of $\L_0$ shows $\cap_{g\in \G}g\L g^{-1}=\{e\}.$

    Finally, to check \ref{Assumption:InnerAutOfGrp} holds. Suppose $\delta$ is an automorphism of $\G$ with $\delta(\L)=\Lambda.$ According to \cite[Corollary 4.3.9]{Mommaerts} there are automorphisms $\delta_1,\delta_2\in \Aut(\G_0)$ such that either $\delta(g,h)=(\delta_1(g),\delta_2(h))$ for all $(g,h)\in \G$ or $\delta(g,h)=(\delta_1(h),\delta_2(g))$ for all $(g,h)\in \G.$ We claim the second situation cannot occur. Indeed, if we could have $\delta(g,h)=(\delta_1(h),\delta_2(g))$ and $\delta(\L)=\L $ then we would have $\delta_2(x)\in \mu(\L_0)$ for all $x\in \L_0.$ Furthermore, by \cite[Lemma 4.3.11]{Mommaerts} up to inner conjugacy, there are automorphisms $\theta_1,\theta_2$ of $A_\infty$ such that either $\delta_2=\theta_1*\theta_2$ or $\delta_2=\Delta\circ (\theta_1*\theta_2)$ where $\Delta\in \Aut(A_\infty*A_\infty)$ flips the two free factors. Hence, we find some element $g\in \G_0$ such that $\Ad(g)$ conjugates $\mu(\L_0)$ into either $\langle \theta_1(a_n)\theta_2(b_n):n \rangle$ or $\langle\theta_1(b_n)\theta_2(a_n) \rangle$ - where in the second case we view $\theta_1(b_n)$ in the first free product factor, and $\theta_2(a_n)$ in the second. Then, \cite[Lemma 4.3.5]{Mommaerts} shows that either $\{\mu(a_n):n\geq 1 \}=\{\theta_1(a_n):n\geq 1 \}$ or $\{ \mu(a_n):n\geq 1\}=\{\theta_1(b_n): n\geq 1 \}.$ Considering the orders of the elements involved, the second case cannot occur at all, while the first one implies $\theta_1(a_n)=\mu(a_n)$ for all $n.$ Nevertheless, the $a_n$'s generate $A_\infty$ and this leads to $\theta_1(A_\infty)\subseteq \mu(A_\infty)$ contradicting that $\theta_1$ is an automorphism.

    Thus, we must have $\delta(g,h)=(\delta_1(g),\delta_2(h))$ for all $(g,h)\in \G.$ Since $\delta(\L)=\L$ we must have $\delta_1(\L_0)=\L_0$ as well as $\delta_2(\L_1)=\L_1,$ where $\L_1=\mu(\L_0).$ Using again an application of \cite[Lemma 4.3.5,Lemma 4.3.11]{Mommaerts}  we find that $\delta_1$ is an inner automorphism of $\G_0$ and, up to inner conjugacy, $\delta_2$ is a free product of two automorphisms of $\A_\infty$ both of which are the identity on $\mu_0(A_\infty).$ Nevertheless, $\mu_0(A_\infty)$ is precisely the subgroup of $A_\infty$ consisting of those elements $\sigma$ with $\sigma(1)=1.$  It is known that the only automorphism of $A_\infty$ which acts as the identity on this subgroup is $\id_{A_{\infty}}$ itself and the conclusion follows. 
\end{proof}

As a corollary we can now prove Theorem \ref{TheoremOuterAutomorphism}:

\begin{proof}[Proof of Theorem \ref{TheoremOuterAutomorphism}]
Suppose $(G,\delta)\cong(\Aut(A_0,\p_0)^{H_0},\s^{\p_0})$ is a centraliser group with $(A_0,\p_0)$ a III$_1$ factor endowed with a faithful normal state, and $H_0$ a group of state-preserving automorphisms. Note by separability we may assume $H_0$ to be countable without changing its centraliser in $\Aut(A_0,\p_0).$ Choose any property (T) II$_1$ factor $(P_0,\t_0)$ and note we can also realise $(G,\delta)$ as a centraliser group acting on $(A_0\tens P_0, \p_0\otimes \t_0).$ Indeed $G\times \id_{P_0}$ is the centraliser of the group $H\leq \Aut(A_0\tens P_0, \p_0\otimes \t_0)$ generated by $H_0\times \id_{P_0}$ and $\{ \id \otimes \Ad(u_n): n\geq 1\}$ where $(u_n)_n$ is a sequence of unitaries dense in $\U(P_0).$ Furthermore, this isomorphism still identifies $\delta$ with the modular automorphism group $\sigma^{\p_0\otimes \t_0}=\s^{\p_0}\otimes \id_{P_0}.$  

Consider now the pair of groups $\L\leq \G$ from construction \ref{GroupConstruction} and note by \cite[Lemma 4.3.1]{Mommaerts} the group $\L$ is isomorphic to $\F_\infty$ -the free group on countably infinitely many generators. Consequently we can choose a surjective homomorphism $\beta:\L\to H$ whose kernel is itself a copy of $\F_\infty$ and we view $\beta$ as an action of $\L$ on $(A_0\tens P_0,\p_0\otimes \t_0).$  We then construct the coinduction $(M,\p):=M(A_0\tens P_0,\p_0\otimes \t_0, \L ,\G, \b)$ which by Proposition \ref{AssumptionsHold} satisfies the assumptions of Theorem \ref{AutomorphismComputation} once we note $\G$ enjoys Haagerup's property since this is preserved under both free and direct products. It follows $(G,\delta)\cong (\Out(M),\delta_M).$
    
\end{proof}

As explained in the introduction, Theorem \ref{MainTheorem} is now a consequence of Theorems \ref{TheoremCentralisers}, \ref{TheoremOuterAutomorphism} and \cite[Remark D]{VaesLocCompactGroups}.

%% file: CocycleSuperrigidity.tex
This section is dedicated to proving the superrigidity result invoked in Lemma \ref{Lemma:ApplyingCocycleSuperrigidity}. In \cite{PopaCocycle} and \cite{PopaSpectralGap}, Popa introduced a deformation property for group actions, which he called $s$-malleability, and proved cocycle superrigidity for $s$-malleable actions under sufficiently strong rigidity assumptions. Several variants of Popa's cocycle superrigidity theorems appeared in the literature, see e.g.\ \cite[Theorem A, Theorem B]{DrimbeCocycleSuperrigidty}, \cite[Theorem 0.1, Theorem 0.3]{PetersenSinclair} or \cite[Theorem A]{DrimbeIoanaPetersen}. In each of these cases, the group action satisfies Popa's abstract version of $s$-malleability introduced in \cite{PopaICM} and the proof follows the same approach as in \cite{PopaCocycle} and \cite{PopaSpectralGap}. A slightly new proof was needed for each of these variants of Popa's theorem because abstract relative $s$-malleability together with spectral gap rigidity does not suffice to obtain cocycle superrigidity. Both assumptions had to be complemented in each variant by a structural property of the specific family of actions under consideration.

In this section, we propose a new abstract property that, combined with $s$-malleability and spectral gap rigidity, yields cocycle superrigidity. This covers basically all variants of Popa's theorem in the literature and also provides the cocycle superrigidity property that we need in Lemma \ref{Lemma:ApplyingCocycleSuperrigidity}.

Consider a trace preserving group action $\G\overset{\a}\acts (N,\tau)$ and a globally invariant von Neumann subalgebra $P \subset N$. We want to find sufficient conditions that imply that any $1$-cocycle $(w_g)_{g\in \G}$ for $\a$ is cohomologous to a $1$-cocycle taking values in $P$. Popa's initial cocycle superrigidity theorems in \cite{PopaCocycle} and \cite{PopaSpectralGap} consider the case where $\G \acts N_0 \tens P$, with $\G$ only acting on $N_0$ and acting trivially on $P$. The question then becomes if every $1$-cocycle for this action is cohomologous to a group homomorphism $\G \to \U(P)$.

In Definition \ref{s-malleable}, we recall Popa's notion of $s$-malleability relative to $P \subset N$. Roughly speaking, this means that the action $\G\overset{\a}\acts N$ extends to an action $\G\overset{\aa}\acts \NNN$ such that $\NNN$ admits a $1$-parameter group of automorphisms $(\theta_t)_{t \in \R}$ that commute with $\tilde{\a}$ such that $\theta_t$ acts as the identity on $P$, but deforms ``everything else''. Given a $1$-cocycle $(w_g)_{g\in \G}$ for $\a$, Popa's proof has three steps. First, under a rigidity assumption on a subgroup $\L < \G$, one deduces that the deformation $\theta_t$ converges to the identity uniformly on $(w_h)_{h \in \L}$ as $t \to 0$. We do this in Theorem \ref{Rigidity}. Next, assuming such a uniform convergence of the deformation, we want to deduce that $(w_h)_{h \in \L}$ is cohomologous to a $1$-cocycle taking values in $P$. As far as we know, $s$-malleability alone does not suffice to reach this goal. In Theorem \ref{CocycleSuperrigidity}, we provide an abstract version of the extra conditions that are needed. This is the main point where we unify the numerous earlier variants of cocycle superrigidity. Finally, under sufficient normality assumptions on $\L < \G$, untwisting a $1$-cocycle on $\L$ implies untwisting on the whole of $\G$. Also for this step, we provide sufficient abstract conditions in Lemma \ref{FurtherUntwisting}.

\begin{definition}{\cite{PopaCocycle,PopaICM}}\label{s-malleable}
    Suppose $\G\overset{\a}\acts (N,\t)$ is a trace-preserving action of a group on a tracial von Neumann algebra, with a globally invariant von Neumann subalgebra $P.$ An s-malleable extension of the action $\a$ relative to $P$ consists of a trace-preserving action $\G\overset{\aa}\acts (\NNN,\tilde{\t})$ together with a flow $\R\overset{\theta}\acts (\NNN,\tilde{\t})$ and a $2$-periodic time reversal automorphism $\y\in \Aut(\NNN,\tilde{\t})$ satisfying the following:
    \begin{enumerate}[label=\roman*)]
        \item $N$ is a von Neumann subalgebra of $\NNN$ such that $\tilde{\t}|_N=\t$ and $\aa|_N=\a.$
        \item $\theta$ and $\gamma$ commute with $\aa.$
        \item $N\subseteq \NNN^{\gamma}$ and $P\subseteq \NNN^\theta$
        \item $\theta_t\circ \y=\y\circ \theta_{-t}$ for all $t\in \R.$
        \item $E_N\left(\theta_1(x)\right)=E_P(x)$ for all $x\in N.$

    \end{enumerate}
\end{definition}

To finish setting up the scene, we remark that although the end goal concerns genuine cocycles, the approach we take relies on locally untwisting first and subsequently gluing the pieces back together. In order to do so we appeal to the notion of a generalised 1-cocycle, which we recall below.
\begin{definition}{\cite[§   1.4]{PopaBernoulli}}
    Let $\G\overset{\a}\acts N$ be an action of a countable discrete group on a von Neumann algebra. A \textit{generalised} $1$-cocycle for the action $\a$ consists of a pair $\left(p,(w_g)_{g\in \G} \right)$ where $p\in N$ is a non-zero projection and for each $g\in \G,$ $w_g\in N$ is a partial isometry satisfying the following:
    \begin{enumerate}[label=\roman*)]
        \item $w_gw_g^*=p$ and $w_g^*w_g=\a_g(p)$ for all $g\in \G$
        \item $w_{gh}=w_g\a_g(w_h)$ for all $g,h\in \G.$
  \end{enumerate}

We say two generalised $1$-cocycles $(p,(u_g)_{g\in \G})$ and $(q,(w_g)_{g\in \G})$ for $\a$ are cohomologous if there is some partial isometry $v\in N$ such that $vv^*=p,v^*v=q$ and $u_g\a_g(v)=vw_g.$
\end{definition}

\subsection{Untwisting theorem}

We begin by formalising a number of structural assumptions for a group representation which we believe provide the right framework where one can apply the ideas of Popa.  For $iii)$ below, given a Hilbert space $\K$ we denote by $\text{HS}(\K)$ the space of Hilbert-Schmidt operators on $\K$ with its Hilbert space structure. Note moreover, if $A,B$ are von Neumann algebras and $\H$ an $A$-$B$ bimodule then $\text{HS}(\K)\otimes \H$ is canonically a $B(\K)\tens A$ - $B(\K)\tens B$ bimodule.

\begin{definition}\label{CocycleWeakMixing}
Suppose $\G\overset{\a}\acts A, \G\overset{\b}\acts B$ are trace-preserving actions of a countable discrete group on tracial von Neumann algebras $A$ and $B$ and $\G\overset{\pi}\acts \H$ a unitary representation of $\G$ on an $A$-$B$ bimodule.
    \begin{enumerate}[label=\roman*)]
        \item We say $\pi$ is a bimodule representation if $\pi_g(a\xi b)=\a_g(a)\pi_g(\xi)\b_g(b)$ holds for all $g\in \G, a\in A, b\in B$ and $\xi\in \H.$ We denote this by $\G\overset{\bisub{\a}{\pi}{\beta}}\acts \bisub{A}{\H}{B}.$
        \item If $A=B$ and $\a=\b$ and $\G \overset{\bisub{\a}{\pi}{\a}}\acts \bisub{A}{\H}{A}$ is a bimodule representation, we say it is cocycle ergodic if whenever $(p,(u_g)_{g\in \G})$ is a generalised $1$-cocycle for $\a$,  the twisted representation $\pi^{(u)}_g(\xi)=u_g\pi_g(\xi)u_g^*$ of $\G$ on $p\H p$ is ergodic.

\item If $\G\overset{\bisub{\a}{\pi}{\beta}}\acts \bisub{A}{\H}{B}$ is a bimodule representation, we say it is cocycle weakly mixing if whenever $\K$ is a separable Hilbert space, $(p,(u_g)_{g\in \G})$ and $(q,(w_g)_{g\in \G})$ are generalised $1$-cocycles for the actions $\id\otimes \a,\id\otimes \b$ on $B(\K)\tens A,B(\K)\tens B$ with $p,q$ of finite trace, the twisted representation $\pi_g^{(u,w)}(\xi)=u_g(\id\otimes \pi_g)(\xi)w_g^*$ on $p(HS(\K)\otimes \H)q$ is ergodic.
       % \item Given a bimodule representation $\G\overset{\prescript{}{\a}{\pi}_\b}\acts \prescript{}{A}{\H}_B$ and a subgroup $\LL$ of $\G$ we say the inclusion $\LL\hookrightarrow \G$ is $\w q$-rigid relative to $\prescript{}{\a}{\pi}_\b$ if there is some ordinal $i$ and an increasing family of subgroups $(\LL_j)_{0\leq j\leq i}$ such that $\LL_0=\LL,\LL_i=\G$ and for each $j\leq i$ we have that $\LL_j$ is generated by elements $g$ with the property that the restriction of $\prescript{}{\a}{\pi}_{\b}$ to  $g\LL_j'g^{-1}\cap \LL_j'$ is weakly mixing relative to cocycles, where we define $\LL_j'=\cup_{k<j}\LL_k.$
    \end{enumerate}
\end{definition}

\begin{remark}
    To motivate the terminology, note the following:

    \begin{enumerate}[label=\roman*)]
\item If $A=B=\C$ then a bimodule representation is just a unitary representation of the group and a non-trivial generalised $1$-cocycle is a character for the group. As such, in this particular instance, cocycle ergodicity is equivalent to ergodicity of the representation. Furthermore, cocycle weak mixing is equivalent to saying that for any finite dimensional representation $u:\G\to \U(n)$ and $w:\G\to \U(m),$ the representation $u\otimes w\otimes \pi$ remains ergodic. Using also the more general point $ii)$ below, we see that in this case, cocycle weak mixing is also equivalent to the usual notion of weak mixing.

    \item The notion of cocycle weakly mixing from $iii)$  implies in particular that all of the twisted actions $\pi^{(u,w)}$ as defined above are weakly mixing in the usual sense. Indeed, if $(p,(u_g)_g)$ and $(q,(w_g)_{g\in \G})$ are generalised $1$-cocycles in $B(\K)\tens A$ and $B(\K)\tens B$ respectively such that $\pi^{(u,w)}$ had a finite-dimensional subrepresentation, which we view as $\rho:\G\mapsto \U(\C^n),$ then considering its contragredient, we see that $\overline{\rho}\otimes u= (1_n\otimes p, (\overline{\rho}_g\otimes u_g)_g)$ is still an $\a$-cocycle with finite support in $B(\K^{\oplus n})\tens A$ and the twisted representation $\pi^{\overline{\rho}\otimes u,w}$ has $\overline{\rho}\otimes \rho$ as a subrepresentation, but the latter contains the trivial representation which contradicts ergodicity.

    \end{enumerate}

\end{remark}
With the above notions, the following holds -- note by $(\ell^2)^*\tens N$ we mean a `row operator' $V=(V_n)_{n\geq 1}$ with $V_n\in N$ for all $n$ and such that $\sum_nV_nV_n^*$ converges in the strong operator topology to an element of $N$:

\begin{theorem}\label{CocycleSuperrigidity}
    Suppose $\G\overset{\a}\acts (N,\t)$ is a trace-preserving action of a group on a von Neumann algebra which globally invariates a subalgebra $P$ and let $\G\overset{\aa}\acts (\NNN,\tilde{\t})$ be an s-malleable extension of $\a$ relative to $P$ with flow $\theta$ and time reversal $\gamma.$
    Consider the bimodule representations below and assume $i)$ is cocycle weakly mixing while $ii)$ and $iii)$ are cocycle ergodic:
    \begin{enumerate}[label=\roman*)]
        \item $\G\overset{\bisub{\a}{\a}{\a}}\acts \bisub{P}{\left(L^2(N)\ominus L^2(P) \right)}{P}$
        \item $\G\overset{\bisub{\a}{\aa}{\a}}\acts \bisub{N}{\left(L^2(\NNN)\ominus \overline{\theta_1(N)N }\right)}{N}$ - we view this as an $N$-$N$ bimodule via $x.\xi.y=\theta_1(x)\xi y$
        \item      $ \G\overset{\bisub{\a}{\aa}{\a}}\acts \bisub{N}{\left(L^2(\NNN)\ominus L^2(N) \right)}{N}.$
    \end{enumerate}
    Let $(p,(w_g)_{g\in \G})$ be a generalised $1$-cocycle for the action $\a$ and assume for every  $\e>0$ there is some $t_0>0$ such that $\norm{w_g-\theta_t(w_g)}_2<\e$ for all $g\in \G$ and all $|t|<t_0.$

     Then there is a finite-trace projection $q$ in $B(\ell^2)\tens P$ together with a non-zero partial isometry $V\in (\ell^2)^*\tens N$ and a generalised $1$-cocycle $(q,(c_g)_{g\in \G})$ for the action $\id\otimes \a$ of $\G$ on $B(\ell^2)\tens  P$ such that $$VV^*=p, V^*V=q \text{ and } w_g\a_g(V)=Vc_g$$ for all $g\in \G.$
%Then, there is a sequence of projections $(p_i)_{i\geq 1}$ in $N$ with $\sum_i p_i=p$ and for each $i$ a positive integer $n_i,$ a partial isometry $V_i\in M_{1,n_i}(\C)\otimes N$ and a generalised $1$-cocycle $(q_i,(c_g^{(i)})_{g\in \G})$ for $\G\overset{\id\otimes \a}\acts M_{n_i}(\C)\otimes P$ satisfying $$V_iV_i^*=p_i, V_i^*V_i=q_i \text{ and } V_ic_g^{(i)}=w_g\a_g(V_i) \text{ for all } g\in \G \text{ and } i\in \N_{>0}.$$

\end{theorem}

\begin{proof}

\textbf{Step 1:}

Choose $\e<\sqrt{\t(p)}$ and $m\in \N$ large enough so that $t=2^{-m}$ satisfies both $\norm{w_g-\theta_t(w_g)}_2<\e$ and $\norm{p-\theta_t(p)}_2<\e.$

As in \cite[Lemma 2.12, 1.]{PopaCocycle}, we consider the w*-closed convex hull of $\{w_g\theta_t(w_g^*):g\in \G\}$ which is stable under the twisted action $\xi \mapsto w_g\aa_g(\xi)\theta_t(w_g^*)$ of $\G$ on $pL^2(\NN)\theta_t(p)$ and therefore the element $X\in p\NN\theta_t(p)$ of minimal $\norm{\cdot}_2$-norm in this set is invariant under this action. The condition $\norm{w_g-\theta_t(w_g)}_2<\e$ for all $g\in \G$ ensures $\norm{\theta_t(p)-X}_2\leq \e$ ensuring $X\neq 0.$ Noting furthermore $\theta_t\circ \gamma$ sends every $w_g\theta_t(w_g^*)$ to $\theta_t(w_g)w_g^*=(w_g\theta_t(w_g^*))^*$ it follows that also $\theta_t(\y(X))=X^*.$ By considering the polar decomposition of $X$ we find a partial isometry $W_0\in p\NN\theta_t(p)$ satisfying $$w_g\aa_g(W_0)\theta_t(w_g^*)=W_0 \text{ and } \theta_t(\y(W_0))=W_0^*.$$

In particular, $w_g\aa_g(W_0W_0^*)w_g^*=W_0W_0^*$ so the bimodule representation in $iii)$ being cocycle ergodic ensures $W_0W_0^*\in N.$

\bigskip

We then proceed inductively and define for every $n\geq 0$ a partial isometry $W_{n+1}$ by $$W_{n+1}=W_n\theta_{2^nt}(W_n)\in pN\theta_{2^{n+1}t}(p).$$

By direct computations, if $w_g\aa_g(W_n)\theta_{2^nt}(w_g^*)=W_n$ holds then also $w_g\aa_g(W_{n+1})\theta_{2^{n+1}t}(w_g^*)=%w_g\aa_g(W_n)\theta_{2^nt}(w_g^*)\theta_{2^nt}(w_g\aa_g(W_n)\theta_{2^nt}(w_g^*))=
W_{n+1}$ follows and similarly if $\theta_{2^nt}(\y(W_n))=W_n^*$ then also  $\theta_{2^{n+1}t}(\y(W_{n+1}))=%\theta_{2^{n+1}t}(\y(W_n))\theta_{2^nt}(\y(W_n))=\theta_{2^nt}(W_n^*)W_n^*=
W_{n+1}^*.$

Finally, we note if $W_{n}W_{n}^*\in N$ then $$W_{n+1}W_{n+1}^*=W_n\theta_{2^nt}(W_nW_n^*)W_n^*=W_n\theta_{2^nt}(\gamma(W_nW_n^*))W_n^*=(W_nW_n^*)^2=W_nW_n^*.$$

In particular, we find that $W_m\in p\NN\theta_1(p)$ is a non-zero partial isometry satisfying $$w_g\aa_g(W_m)\theta_1(w_g^*)=W_m.$$

\textbf{Step 2:}

We claim the element $W=W_m$ found above leads to a finitely generated right $P$-submodule $L$ of $L^2(N)$ satisfying $w_g\a_g(L)=L$ for every $g\in \G.$ Indeed, note firstly the bimodule representation in $ii)$ being cocycle ergodic implies $W\in \overline{N\theta_1(N)}^{\norm{\cdot}_2}.$ Then, similar to \cite[Lemma 3.4]{PopaCocycle} the map $N\otimes N\ni a\otimes b\mapsto a\theta_1(b)$ descends to a unitary equivalence between the $N-N$ bimodules $L^2(N)\otimes_PL^2(N)$ and $\overline{N\theta_1(N)}^{\norm{\cdot}_2}$ and at the same time $L^2(N)\otimes_P L^2(N)$ is canonically isomorphic to $L^2\<N,e_P\>$ under $a\otimes_Pb\mapsto ae_Pb.$ Furthermore, as in \cite[Lemma 3.3]{PopaCocycle} since every $\a_g$ leaves $P$ globally invariant, it induces an automorphism of the basic construction $\<N,e_P\>$ given by $\wh{\a}_g(ae_Pb)=\a_g(a)e_P\a_g(b)$ and under the above isomorphism of $N$-$N$ bimodules $L^2\<N,e_P\>\cong \overline{N\theta_1(N)}^{\norm{\cdot}_2}$ the unitary representation $\overline{pN\theta_1(Np)}^{\norm{\cdot}_2}\ni \xi \mapsto w_g\aa_g(\xi)\theta_1(w_g^*)$ translates to the representation $pL^2\<N,e_P\>p\ni \eta\mapsto w_g\wh{\a}_g(\eta)w_g^*.$

In particular, we can interpret the $W$ above as an element $\xi\in L^2\<N,e_P\>$ satisfying $w_g\wh{\a}_g(\xi)w_g^*=\xi.$ Viewing $\xi$ as an unbounded operator on $L^2\<N,e_P\>$ affiliated with $\<N,e_P\>$ we can furthermore consider the positive unbounded integrable operator $\xi^*\xi$ and by choosing an appropriate spectral projection we find a non-zero finite-trace projection $e\in \<N,e_P\>$ with $w_g\wh{\a}_g(e)w_g^*=e$ and consequently, the right $P$-submodule $\mathcal{L}=eL^2(N)$ is a right $P$-submodule of $L^2(N)$ of finite $(P,\tau)$ dimension which satisfies $w_g\a_g(\LL)=\LL.$

  In order to extract a finitely-generated submodule, we use  a number of facts involving the classification of modules over a tracial -- not necessarily factorial -- von Neumann algebra (see for example \cite[§ 9.3]{AnanthamanPopa}). Begin by identifying the centre of $P$ with $L^{\infty}(X,\mu)$ for some standard probability space $(X,\mu),$ such that $\t|_P$ is induced by $\mu$ and define $\wh{X}_+$ as the cone of all measurable functions $X\to [0,\infty].$ Since the basic construction $\<N,e_P\>$ is semifinite and its coincides with $\Z(P)\cong L^\infty(X,\mu),$ there is a centre-valued operator valued weight $\wh{E}_Z:\<N,e_P\>\to \wh{X}_+$ which characterises right $P$-submodules of $L^2(N)$ as follows: for a projection $f\in \<N,e_P\>$ the right $P$-module $fL^2(N)$ is determined up to isomorphism by $\wh{E}_Z(f).$ Furthermore, $\wh{E}_Z(f)$ relates to the $(P,\tau)$-dimension of the module in the following way: $fL^2(N)$ is finitely generated if and only if $\wh{E}_Z(f)$ is essentially bounded, while $fL^2(N)$ has finite $(P,\tau)$-dimension if and only if $\wh{E}_Z(f)$ is integrable.

    Finally, in our case, since the projection $e\in p\< N,e_P\> p$ as defined above satisfies $e=w_g\wh{\a}_g(e)w_g^*$ we find the following $$\wh{E}_Z(e)=\wh{E}_Z(w_g\wh{a}_g(e)w_g^*)=\wh{E}_Z(\wh{\a}_g(e))=\a_g\left(\wh{E}_Z(e)\right)$$
    where the second equality holds by traciality of $\wh{E}_Z$ and the last follows from the intrinsic characterisation of $\wh{E}_Z$ as described for example in \cite[Ch. V, Theorem 2.34]{TakesakiI}. Thus, $\wh{E}_Z(e)$ is a $\G$-invariant integrable element of $\wh{X}_+$ so by considering an appropriate spectral projection we can find a non-zero central projection $e_0\in \mathcal{Z}(\<N,e_P\>)$ which is $\G$-invariant. Consequently, the right $P$-module $L=e_0\LL$ is finitely generated and still satisfies $w_g\a_g(L)=L.$

\bigskip

\textbf{Step 3:} Partial Untwisting

We claim we can find some $n\in \N_{>0},$ a projection $q\in M_n(P)$ which is part of a generalised $1$-cocycle $(q,(c_g)_{g\in \G})$ for the action $\G\overset{\id\otimes \a}\acts M_n(P)$ and a non-zero partial isometry $V\in M_{1,n}(\C)\otimes N$ satisfying the following: $$VV^*\leq p, V^*V=q \text{ and } w_g\a_g(V)=Vc_g \text{ for all } g\in \G.$$

Here we use an argument similar to \cite[Theorem 2.1]{PopaStrongRigidity}. Indeed, from the above bimodule $L$ we find some $n\in \N_{>0},$ a non-zero diagonal projection $q=(q_i\delta_{i,j})_{i,j}\in M_n(P)$ and a right $P$-linear unitary $u:q(M_{n,1}(\C)\otimes L^2(P))\to L\subseteq pL^2(N).$

Let $\e_i=(\delta_{i,j})_j$ be the canonical basis of $M_{n,1}(\C)\otimes L^2(P)$ and define $\xi_i=u(q\e_i) \in L$ as well as $Z=(\xi_1,\xi_2,...,\xi_n)\in M_{1,n}(\C)\otimes L^2(N).$ Furthermore, consider for every $g\in \G$ and every $1\leq i\leq n$ the element $\eta_i^{(g)}:= u^*(w_g\a_g(\xi_i))\in M_{n,1}(\C)\otimes L^2(P)$ and note in fact $\eta_i^{(g)}\in M_{n,1}(\C)\otimes P$ as this element is $P$-bounded. Define $c_g:=(\eta_1^{(g)},\eta_2^{(g)},...,\eta_n^{(g)})\in M_n( P).$

Firstly, we claim each $c_g$ is a partial isometry.
Indeed, note first, because we've chosen $q$ diagonal, we have $q\e_i=\e_iq_i$ so that in fact $c_g\in qM_n( P)\a_g(q).$ In turn, if $\underline{x}=(x_1,x_2,...,x_n)^t\in \a_g(q)(M_{n,1}(\C)\otimes P)$ then considering $c_g\underline{x}$ we have the following:
$$c_g\underline{x}=\sum_i\eta_i^{(g)}x_i=u^*\left(w_g\sum \a_g(\xi_i)x_i \right)=u^*\left(w_g\a_g u\left(\sum q\e_i\a_g^{-1}(x_i) \right) \right)=u^*\left(w_g\a_g u\left( \a_g^{-1}(\underline{x}) \right) \right)$$
where $u(\a_{g}^{-1}(\underline{x}))$ denotes $u\circ \a_{g}^{-1}$ applied pointwise to the components of $\underline{x}.$

This shows $\norm{c_g\underline{x}}_2=\norm{x}_2$ for all $\underline{x}\in \a_g(q)(M_{n,1}(\C)\otimes P)$ proving $c_g^*c_g=\a_g(q).$ The fact that $M_n(P)$ is tracial then shows also $c_gc_g^*=q.$

Now we show $Zc_g=w_g \a_g(Z).$ Indeed, say $c_g=(y_{i,j})_{i,j}\in qM_n(P)\a_g(q).$ Then

$$(Zc_g)_j=\sum \xi_i y_{i,j}=\sum u(q\e_i y_{i,j})=u(\eta_j^{(g)})=w_g\a_g(\xi_j) $$ which is precisely to say $$Zc_g=w_g\a_g(Z).$$

View $Z$ as an element of $M_n\otimes L^2(N)$ supported on the first row only and further consider this as an unbounded operator on $M_n(\C)\otimes L^2(N)$ affiliated with $M_n(N).$ Now consider its polar decomposition $Z=V|Z|.$ Then $V$ is also supported on the first row only and we can therefore view $V$ as an element of $M_{1,n}(\C)\otimes N.$ The relation $Zc_g=w_g\a_g(Z)$ ensures also $Vc_g=w_g \a_g(V)$ holds.

Finally, we still need to ensure $(c_g)_g$ is a cocycle. So fix $g,h\in \G$ and say $c_h=(y_{i,j})_{i,j}.$

Then, the $j^{\text{th}}$ column of $c_g\a_g(c_h)$ is given by \begin{align*}
\begin{split}
\sum_i \eta_i^{(g)}\a_g(y_{ij})&= u^*\left(w_g\a_g\left( \sum_i\xi_i y_{i,j}   \right)\right)\\
&=u^*\left(w_g \a_g u\left(\sum_iq\e_iy_{i,j} \right)\right)=u^*(w_g\a_gu(\eta_j^{(h)}))\\
&=u^*\left(w_g\a_g(w_h\a_h(\xi_j)) \right)=u^*(w_{gh}\a_{gh}(\xi_j))\\
&=\eta_j^{(gh)}.
\end{split}
\end{align*}

so that indeed $c_g\a_g(c_h)=c_{gh}$ and the cocycle identity holds.

So far $VV^*\leq p$ since $pZ=Z$ and $V^*V\leq q$  by construction. However, the relation $Vc_g=w_g\a_g(V)$ ensures  $c_g\a_g(V^*V)c_g^*=V^*V$ so if the bimodule representation $i)$ in the hypothesis is cocycle weakly mixing then $V^*V\in M_n(P)$ follows.   Replacing $q$ by $V^*V$ and $(c_g)_g$ by $(V^*Vc_g)_g$ yields the claim.

\textbf{Step 4:}

Consider the family $\mathcal{F}$ of quintuples $(r,n,q,(c_g)_{g\in \G}, V)$ with $r\in pNp, n\in \N_{>0}, V\in M_{1,n}(\C)\otimes N$ a non-zero partial isometry and $(q,(c_g)_{g\in \G})$ a generalised $1$-cocycle for the action $\G\overset{\id\otimes \a}\acts M_n(\C)\otimes P$ which satisfy

$$VV^*=r, V^*V=q \text{ and } Vc_g=w_g\a_g(V) \text{ for all } g\in \G.$$

Using Zorn's lemma, we choose a maximal subfamily $\mathcal{G}=(r_i,n_i,q_i,(c_g^{(i)})_{g\in \G},V_i)_{i\geq 1}$ with the property that the $r_i$'s are pairwise orthogonal, and note this forces $\mathcal{G}$ to be countable. We note $V_ic_g^{(i)}=w_g\a_g(V_i)$ implies $w_g\a_g(r_i)w_g^*=r_i$ for all $i$ and therefore the projection $r=\sum_i r_i$ itself is fixed by $w_g\a_g(\cdot)w_g^*$ and consequently $((p-r), ((p-r)w_g)_{g\in \G)}$ remains a generalised $1$-cocycle for $\a.$ An $\frac{\e}{2}$ argument shows this cocycle still satisfies the assumptions in the hypothesis and therefore maximality of $\mathcal{G}$ forces $r=p$ which yields the conclusion.

\end{proof}

\subsection{Rigidity and passing to overgroups}
Following the philosophy of \cite{PopaCocycle} and \cite{PopaSpectralGap}, we provide below two rigidity conditions on the group side which ensure that for any s-malleable actions, and any generalised $1$-cocycle for the action, the deformation is automatically uniform on the cocycle. Condition $a)$ is \cite[Lemma 4.4]{PopaBernoulli}, condition $b)$ is inspired by \cite[Theorem 1.1]{PopaSpectralGap}.

Firstly, we introduce one more definition:

\begin{definition}\label{CocycleSpectralGap}
    Suppose $\G\overset{\a}\acts A, \G\overset{\b}\acts B$ are actions of a countable discrete group on von Neumann algebras $A$ and $B$ and $\G\overset{\bisub{\a}{\pi}{\b}}\acts \H$ a bimodule representation of $\G.$

    %\begin{enumerate}[label=\roman*)]
%        \item We say $\bisub{\a}{\pi}{\b}$ has cocycle-stable spectral gap if for any generalised $1$-cocycles $(p,(u_g)_{g\in \G}))$ and $(q,(w_g)_{g\in \G})$ for $\G\overset{\id\otimes \a}\acts M_n(A)$ and $\G\overset{\id\otimes \b}\acts M_m(B)$ the twisted representation $\pi^{(u,w)}$ of $\G$ on $pM_{n,m}(\H)q$ has spectral gap.
         We say $\bisub{\a}{\pi}{\b}$ has cocycle-uniform spectral gap if the family of all twisted representations $\pi^{(u,w)}$, with $u,w$ generalised $1$-cocycles on $A$ and $B$ respectively, has uniform spectral gap. That is, there exist a finite subset $F\subseteq \G$ and some $K>0$ such that whenever $(p,(u_g)_{g\in \G})$ and $(q, (w_g)_{g\in \G})$ are generalised $1$-cocycles on $A$ and $B,$ the following holds for all $\xi\in p \H q$: $$K\sum_{g\in F}\norm{u_g\pi_g(\xi)w_g^*-\xi}^2\geq \norm{\xi}^2.$$
    %\end{enumerate}
\end{definition}

Before getting into the theorem, let us recall Popa's Transversality lemma:

\begin{lemma}{\cite[Lemma 2.1]{PopaSpectralGap}}\label{Transversality}
    Suppose $\G\overset{\a}\acts (N,\t)$ is a trace-preserving action of a group on a von Neumann algebra which globally fixes a subalgebra $P$ and let $\G\overset{\aa}\acts (\NNN,\tilde{\t})$ be an s-malleable extension of $\a$ relative to $P$ with flow $\theta$ and time reversal $\gamma.$ Then the following inequalities hold for all $t\in \R$ and all $x\in N$:
    $$\norm{E_N\left(\theta_t(x)\right)-\theta_t(x) }_2\leq 2\norm{\theta_t(x)-x}_2 \text{ and } \norm{\theta_{2t}(x)-x}_2\leq 2\norm{E_N\left(\theta_t(x) \right)-\theta_t(x)}_2$$
\end{lemma}

\begin{theorem}\label{Rigidity}
Suppose $\G\overset{\a}\acts(N,\tau)$ is a trace-preserving action of a countable discrete group on a tracial von Neumann algebra which admits an s-malleable extension $(\tilde{N},\tilde{\t})$ relative to a globally invariant subalgebra $P$ with flow $\theta$ and time reversal automorphism $\y.$ Let $\L$ be a subgroup of $\G$ such that either of the following conditions hold:

\begin{enumerate}[label=\alph*)]
    \item The pair $(\G,\L)$ has relative property (T).
    \item The bimodule representation $ C_\G(\L)\overset{\bisub{\a}{\aa}{\a}}\acts \bisub{N}{\left(L^2(\NNN)\ominus L^2(N) \right)}{N}$  of the centraliser of $\L$ in $\G$ has cocycle-uniform spectral gap.
  %  \item The bimodule representation $ \L\overset{\bisub{\a}{\aa}{\a}}\acts \bisub{N}{\left(L^2(\NNN)\ominus L^2(N) \right)}{N}$ has cocycle-uniform spectral gap and the action of $C_{\mathcal{M}(\G)}(\L)$ on $L^2(\NNN)\ominus L^2(N)$ is weakly mixing.
\end{enumerate}

Then for any generalised $1$-cocycle $(p,(w_g)_{g\in \G})$ the following holds: $$\lim_{t\to 0}\sup_{g\in \L}\norm{w_g-\theta_t(w_g)}_2=0.$$
\end{theorem}

\begin{proof}
As mentioned, part $a)$ is \cite[Lemma 4.4 b)]{PopaBernoulli} so we only prove part $b)$ here.

According to the cocycle-uniform spectral gap, there is a finite subset $F\subseteq C_\G(\L)$ and some $K>0$ such that $$K\sum_{h\in F}\norm{w_h\a_h(\xi)\a_g(w_h^*)-\xi}_2^2\geq \norm{\xi}_2^2 \text{ for all } \xi \in p\left(L^2(\NNN)\ominus L^2(N)\right)\a_g(p) \text{ and all } g\in \L.$$

Fix some $\e>0$ and choose $t_0>0$ such that for all $h\in F$ and all $|t|<t_0$ both $\norm{w_h-\theta_t(w_h)}_2<\frac{\e}{16\sqrt{K|F|}}$ and $\norm{p-\theta_t(p)}_2<\min\{\frac{\e}{8},\frac{\e}{16\sqrt{K|F|}}\}$ hold. We then claim that for all $t$ with $|t|<2t_0$ we have $\norm{w_g-\theta_t(w_g)}_2<\e$ for all $g\in \L.$

According to Popa's Transversality lemma \cite[Lemma 2.1]{PopaSpectralGap} it suffices to prove $$\norm{(1-E_N)(w_g-\theta_t(w_g))}_2=\norm{\theta_t(w_g)-E_N(\theta_t(w_g))}_2<\frac{\e}{2}$$ for all $|t|<t_0$ and all $g\in \L.$

Therefore, fix some $g\in \L$ and denote by $\xi=(1-E_N)(\theta_t(w_g)-w_g).$ The choice of $t$ ensures $\norm{\xi-p\xi\a_g(p)}_2<\frac{\e}{4}$ so that it suffices to prove $\norm{p\xi\a_g(p)}_2<\frac{\e}{4}.$ Furthermore, by the cocycle-uniform spectral gap it suffices in fact to show $\norm{w_h\a_h(\xi)\a_g(w_h^*)-p\xi\a_g(p)}_2<\frac{\e}{4\sqrt{K|F|}}$ holds for all $h\in F.$ By the choice of $t$ again we also have $\norm{\xi-p\xi\a_g(p)}_2<\frac{\e}{8\sqrt{K|F|}}$ so we only need to check $$\norm{\xi-w_h\a_h(\xi)\a_g(w_h^*)}_2<\frac{\e}{8\sqrt{K|F|}}.$$

Noting however, since $g$ commutes with the elements of $F$ we have $$w_g\a_g(w_h)=w_{gh}=w_{hg}=w_h\a_h(w_g) \text{ for all } h\in F.$$ At the same time we have the following: $$\norm{w_h\a_h(\xi)\a_g(w_h^*)-\xi}_2=\norm{(1-E_N)\left(w_h\a_h(\theta_t(w_g))\a_g(w_h^*)-\theta_t(w_g)\right)}_2\leq \norm{w_h\a_h(\theta_t(w_g))\a_g(w_h^*)-\theta_t(w_g)}_2.$$

Together, these show that for every $h\in F$ we have \begin{align*}
    \begin{split}
        \norm{w_h\a_h(\theta_t(w_g))\a_g(w_h^*)-\theta_t(w_g)}_2\leq 2\norm{w_h-\theta_t(w_h)}_2+\norm{\theta_t(w_h\a_h(w_g)\a_g(w_h^*)-w_g)}_2<\frac{\e}{8\sqrt{K|F|}}
    \end{split}
\end{align*}

and the conclusion follows.

\end{proof}

Finally, we show that a cocycle weakly mixing assumption on the action ensures that once the cocycle untwists when restricted to a sufficiently normal subgroup, it will automatically untwist on the entire group.

\begin{lemma}\label{FurtherUntwisting}
        Suppose $\G\overset{\a}\acts (N,\t)$ is a trace-preserving action of a group on a von Neumann algebra which globally fixes a subalgebra $P$ and let $\G\overset{\aa}\acts (\NNN,\tilde{\t})$ be an s-malleable extension of $\a$ relative to $P$ with flow $\theta$ and time reversal $\gamma.$ Let $(p,(w_g)_{g\in \G})$ be a generalised $1$-cocycle for $\a$ and assume the conclusion of Theorem \ref{CocycleSuperrigidity} holds for the restriction $(p,(w_g)_{g\in \L})$ of the cocycle to a subgroup $\L\leq \G.$ Suppose the bimodule representation $\L\cap h\L h^{-1}\overset{\bisub{\a}{\a}{\a}}\acts \bisub{P}{\left(L^2(N)\ominus L^2(P) \right)}{P}$ is cocycle weakly mixing for all $h\in \G.$ Then the conclusion of Theorem \ref{CocycleSuperrigidity} holds for the entire cocycle $(p,(w_g)_{g\in \G}).$

\end{lemma}

\begin{proof}
Let $V\in (\ell^2)^*\tens N$ be a partial isometry and $(q,(c_g)_{g\in \L})$ a generalised $1$-cocycle for the action $\L\overset{\id\otimes \a}\acts B(\ell^2)\tens P$ where $q$ has finite trace, satisfying $$VV^*=p,V^*V=q \text{ and } Vc_g=w_g\a_g(V) \text{ for all } g\in \L.$$

Then, we may extend the cocycle $(c_g)_{g\in \L}$ by defining $c_g=V^*w_g\a_g(V)$ for all $g\in \G.$ Then, $(c_g)_{g\in \G}$ is automatically a $1$-cocycle for the action $\id\otimes \a,$ with the caveat that a priori it lives in $B(\ell^2)\tens N,$ as opposed to $B(\ell^2)\tens P.$

Nevertheless, we show that our assumptions automatically ensure $c_g\in B(\ell^2)\tens P$ for all $g\in \G.$

Indeed, fix some $g\in \G$ and denote by $\rho:\L\cap g\L g^{-1}\to \L\cap g^{-1}\L g$ the conjugation by $g$ map: $\rho(h)=g^{-1}hg.$ Then, for every $h\in \L\cap g\L g^{-1}$ the cocycle identity yields $$c_h\a_h(c_g)=c_{hg}=c_{g\rho(h)}=c_g\a_{g}(c_{\rho(h)}).$$

Therefore, once we notice $h\mapsto (\a_g(q),\a_g(c_{\rho(h)}))$ is a generalised $1$-cocycle for the action of $\L\cap g\L g^{-1}$ on $B(\ell^2)\tens N,$ the above computation shows $c_g$ is fixed by the $c_h-\a_g(c_{\rho(h)})$ twist of $\a$ and therefore our cocycle weak mixing assumption ensures $c_g\in B(\ell^2)\tens P.$ The conclusion follows.
\end{proof}

\subsection{Application}

The main example we are interested in arises by coinducing an action of a discrete countable group on a III$_1$ factor, passing to the continuous core, and subsequently also cutting down by a finite-trace projection. Note that this is precisely the setting of Lemma \ref{Lemma:ApplyingCocycleSuperrigidity} and indeed this case is not covered by the previously existing cocycle superrigidity results.

\begin{example}\label{CocycleSuperrigidityUsefulVersion}
    Suppose $\L\overset{\b}\acts (A_0,\p_0)$ is a state-preserving action of a countable discrete group on a von Neumann algebra endowed with a faithful normal state. Assume $\L$ is a subgroup of $\G=\G_1\times \G_2$ in such a way that the action of $\G_1$ on $I:=\faktor{\G}{\L}$ has infinite orbits and the action of $\G_2$ on $I$ has no invariant mean. Consider the coinduced action $\a$ of $\G$ on $(A,\p)=(A_0,\p_0)^{\tens I}$ together with the action $c_\p(\a):\G\acts c_\p(A)$ on the continuous core. Finally, let $p\in L_\p(\R)$ be any finite-trace projection. Then, the compressed action of $\G$ on $pc_\p(A)p$ satisfies all the assumptions of Theorem \ref{CocycleSuperrigidity}, Theorem \ref{Rigidity}, and Lemma \ref{FurtherUntwisting} with respect to the subalgebr $pL_\p(\R)$. Consequently, any $1$-cocycle for this action is cohomologous to a group homomorphism $\G\to \U(q(B(\ell^2)\tens pL_\p(\R))q)$ for a finite-trace projection $q\in B(\ell^2)\tens pL_\p(\R).$
\end{example}

\begin{proof}
Firstly, with $N=pc_\p(A)p$ we note that the (compressed) action $c_\p(\a)$ of $\G$ on $N$ is $s$-malleable using the tensor-length deformation introduced in \cite{IoanaTensorLength}.

To see this is the case, let $(L(\mathbb{Z}),\t)$ be a copy of the group von Neumann algebra of $\mathbb{Z}$ with its canonical trace and extend the action $\b$ to an action $\tilde{\b}$ on $(\tilde{A_0},\tilde{\p_0})= (A_0,\p_0)*(L(\mathbb{Z}),\tau)$ by acting trivially on $L(\mathbb{Z}).$ Consequently define $(\tilde{A},\tilde{\p})=(\tilde{A_0},\tilde{\p_0})^{\tens I}$ and coinduce the action $\tilde{\b}$ to action $\tilde{\a}$ on $\tilde{A}.$ Note $\tilde{\a}$ extends $\a$ and when restricted to the copy of $\tens_{i\in I}L(\mathbb{Z}),$ $\tilde{\a}$ is simply a generalised Bernoulli shift. The algebra $\tilde{A}$ comes endowed with a state-preserving flow and time reversal automorphism as follows: let $h\in L(\Z)$ be the unique self-adjoint element with spectrum $[-\pi,\pi]$ such that $e^{ih}=u$ is the canonical unitary generating $L(\mathbb{Z}).$ Then define $\theta_t=\otimes_{k\in I}\Ad(e^{ith}),$ and  $\gamma\in \Aut(\tilde{A},\tilde{\p})$ by letting it act trivially on $A$ and $\y(\pi_k(u))=\pi_k(u^*)$ for every $k\in I.$ Except for the fact that $\tilde{A}$ is not tracial, the triple $(\G\overset{\tilde{\a}}\acts (\tilde{A},\tilde{\p}), (\theta_t)_{t\in \R}, \y)$ satisfies the conditions $i)$-$v)$ in Definition \ref{s-malleable}. This shows that once we pass to the continuous core, and subsequently compress by a projection $p\in L_\p(\R)\subset c_{\tilde{\p}}(\tilde{A})$ the action $\G\overset{c_{\tilde{\p}}(\tilde{\a})}\acts pc_{\tilde{\p}}(\tilde{A})p$ together with the flow $c_{\tilde{\p}}(\theta_t)_t$ and 2-periodic automorphism $c_{\tilde{\p}}(\y)$ provide an s-malleable deformation of the action $\G\acts  pc_\p(A)p.$ For convenience, let us call $\tilde{N}=pc_{\tilde{\p}}(\tilde{A})p.$

In order to check the conditions of Theorem \ref{CocycleSuperrigidity}, Theorem \ref{Rigidity} and Lemma \ref{FurtherUntwisting}, we make heavy use of the fact that all the bimodules involved inherit a certain $\G$-grading coming from the Bernoulli-like structure. For convenience, denote by $\mathcal{F}$ the family of finite subsets of $I$ and let also $\mathcal{F}_0=\mathcal{F}\setminus\{\emptyset\}.$

Indeed, begin by defining for every $F\in \mathcal{F}$  an $N-N$ subbimodule of $L^2(\tilde{N})$ by $$\H_F:= \overline{\text{span}}_{s\in \R} p\left [\otimes_{i\in I} H_i^{(F)}\right]p\l_s$$ where $H_i^{(F)}=L^2(\tilde{A_0})\ominus L^2(A_0)$ if $i\in F$ and $H_i^{(F)}=L^2(A_0)$ otherwise.
Then each $\H_F$ is indeed an $N$-$N$ subbimodule of $L^2(\tilde{N}),$ $\H_\emptyset=L^2(N)$ and $L^2(\tilde{N})=\bigoplus_{F\in \mathcal{F}} \H_F$ is an equivariant decomposition, in the sense that $g\H_F=\H_{gF}$ for every $g\in \G$ and $F\in \mathcal{F}.$

\bigskip

Then, we check that the action satisfies condition $b)$ in \ref{Rigidity} with $\L=\G_1.$ Given that $\G_2\acts I$ has no invariant mean, \cite[Lemma 2.6]{VaesVerraedt} shows the action of $\G_2$ on $\ell^2(\mathcal{F}_0)$ does not admit almost invariant vectors. Therefore, we can find a finite subset $\GG\subseteq \G_2$ and some $K>0$ such that the following holds for all $\xi \in \ell^2(\mathcal{F}_0):$

        $$K\sum_{g\in \GG}\norm{g\xi-\xi}^2\geq \norm{\xi}^2.$$
We claim the pair $(\GG,K)$ witnesses the cocycle-uniform spectral gap property for the action of $\G_2$ on $L^2(\tilde{N})\ominus L^2(N).$ Indeed, fix $\xi\in L^2(\tilde{N})\ominus L^2(N)$ and $(p,(u_g)_{g\in \G}),$  $(q,(w_g)_{g\in \G}))$ generalised $1$-cocycles for the action of $\G_2$ on $N.$ Decompose $\xi=\oplus_{F\neq \emptyset}\xi_F$ along the $\H_F$'s defined above and note then $$ K\sum_{g\in \GG}\norm{u_g\a_g(\xi)w_g^*-\xi}^2=K\sum_{\substack{g\in \GG\\
F\in \mathcal{F}_0}}\norm{\xi_F-u_g\a_g(\xi_{g^{-1}F})w_g^*}^2\geq K\sum_{\substack{g\in \GG\\
F\in \mathcal{F}_0}}\left(\norm{\xi_F}-\norm{\xi_{g^{-1}F}} \right)^2.$$
The claim follows by applying the spectral gap property of $(\GG,K)$ to $(\norm{\xi_F})_{F\in \mathcal{F}_0}\in \ell^2(\mathcal{F}_0).$

Then, by Theorem \ref{Rigidity} for any $1$-cocycle $(w_g)_{g\in \G}$ for $\G\acts N$ the deformation $(\theta_t)_t$ is automatically uniform on $(w_g)_{g\in \G_1}.$ We now check the other assumptions of Theorem \ref{CocycleSuperrigidity} hold with $\G_1$ playing the role of $\G$. We show in fact all three bimodule representations involved are cocycle weak mixing.

We prove this for $\G_1\acts \bisub{N}{(L^2(\tilde{N})\ominus L^2(N))}{N}$ and the same argument applies for the other two bimodule representations as well.

Thus, begin by noting for any Hilbert space $\K$ and any generalised $1$-cocycles $(p,(u_g)_{g\in \G_1})$ and $(q,(w_g)_{g\in \G_1})$ for $\G\acts B(\K)\tens N$ with $p,q$ of finite trace, the $B(\K)\tens N$ -bimodule $L^2(\K)\otimes L^2(\tilde{N})$ admits itself a direct sum decomposition as $\bigoplus _{F\in \mathcal{F}}\tilde{\H}_F$ with $\tilde{\H}_F=L^2(\K)\otimes \H_F$ such that $\tilde{\H_\emptyset}=L^2(\K)\otimes L^2(N)$ and $g\tilde{\H}_F=\tilde{\H}_{gF}$ with each $\tilde{\H_F}$ remaining an $B(\K)\tens N$ - bimodule. As such, if $\eta$ is a fixed point for the twisted action $c_\p(\tilde{\a})^{(u,w})$ then decomposing $\eta=\bigoplus_{\mathcal{F}}\eta_F$ we find that for every $g\in \G_1$ and every $F\in \FF$ the equality $\eta_{gF}=u_g\a_g(\eta_F)w_g^*$ implying in particular $\norm{\eta_F}=\norm{\eta_{gF}}.$ Since $\G_1\acts I$ has infinite orbits, and therefore so does $\G_1\acts \mathcal{F}_0,$ the condition $\sum_{F\in \FF}\norm{\eta_F}_2^2<\infty$ forces $\eta=\eta_{\emptyset}$ proving indeed the bimodule representation of $\G_1$ on $\bisub{N}{(L^2(\tilde{N})\ominus L^2(N))}{N}$ is cocycle weak mixing.

To prove the same is true for the bimodule representations of $\G_1$ on $\bisub{P}{\left(L^2(N)\ominus L^2(P) \right)}{P}$ and  $\bisub{N}{\left(L^2(\NNN)\ominus \overline{\theta_1(N)N }\right)}{N}$ respectively, it suffices to check that they admit similar direct sum decompositions that are $\G$-equivariant.

To this end define first at the level of III$_1$ factors $K_i^{(F)}=L^2(\tilde{A_0})\ominus \overline{\theta_1(A_0)A_0}$ if $i\in F$ and $K_i^{(F)}=\overline{\theta_1(A_0)A_0}$ if $i\notin F$ and subsequently define an $N$-$N$ sub-bimodule of $L^2(\tilde{N})$ by $ \K_F:=\overline{\text{span}}_{s\in \R}p\left[\otimes_{i\in I}K_i^{(F)}\right]p \l_s.$ This settles the action on $\bisub{N}{\left(L^2(\NNN)\ominus \overline{\theta_1(N)N }\right)}{N}.$

For the action on $\bisub{P}{\left(L^2(N)\ominus L^2(P) \right)}{P}$ define first $L_i^{(F)}=L^2(A_0)\ominus \C1_{A_0}$ if $i\in F$ and $L_i^{(F)}=\C1_{A_0}$ otherwise and subsequently define a $P$-$P$ subbimodule of $L^2(N)$ by $\LL_F:=\overline{\text{span}}_{s\in \R}p\left[\otimes_{i\in I}L_i^{(F)}\right]p\l_s.$

The existence of these $\G$-equivariant decompositions at the level of bimodules proves the representations are cocycle weakly mixing. Therefore, Theorem \ref{CocycleSuperrigidity} applies with $\G_1$ in place of $\G,$ but since we've already checked the cocycle weak mixing assumption which ensures also Lemma \ref{FurtherUntwisting} holds, the conclusion holds for the entire $\G$-cocycle.

\end{proof} 